\documentclass[mathpazo]{cicp}

\usepackage{algorithm}      
\usepackage{algpseudocode}  
\usepackage{graphicx}%
\usepackage{multirow}%
\usepackage{amsmath,amssymb,amsfonts}%
\usepackage{amsthm}%
\usepackage{mathrsfs}%
\usepackage[title]{appendix}%
\usepackage{xcolor}%
\usepackage{textcomp}%
\usepackage{manyfoot}%
\usepackage{booktabs}%
\usepackage{algorithm}%
\usepackage{algorithmicx}%
\usepackage{algpseudocode}%
\usepackage{listings}%
\usepackage{subfig}
\usepackage{float}
\begin{document}

\title[Energy stable ML-FEM with ETDRK for DCH under soft confinement]
{An Energy Stable and Boundedness-Preserving Lumped Mass Finite Element Scheme with Exponential Integrator for the Diblock-Copolymer-Homopolymer Model under Soft Confinement}

%


\author[X.~Li et~al.]{Xiao Li\affil{1},
	Baoyan Sun\affil{2} and Zhen Xu\affil{3}\comma\corrauth}

\address{\affilnum{1}\ Key Laboratory of Mathematics and Complex Systems
	(Ministry of Education), School of Mathematical Sciences,
	Beijing Normal University, Beijing, 100875, China. \\
	\affilnum{2}\  School of Mathematical Sciences,
	Beijing Normal University, Beijing, 100875, China. \\
	\affilnum{3}\ School of Mathematics, Statistics and Mechanics,
	Beijing University of Technology, Beijing, 100124, China.}

\emails{{\tt lixiao@bnu.edu.cn} (X.~Li),
	{\tt 202631130062@mail.bnu.edu.cn} (B.~Sun),
	{\tt xuzhenmath@bjut.edu.cn} (Z.~Xu)}

\begin{abstract}
In this paper, we consider the Diblock-Copolymer-Homopolymer model,
a coupled system characterizing micro- and macro-phase separations deduced by a multi-parameter free energy functional with a nonlocal term, to investigate the self-assembly of copolymers under soft confinement. 
The main challenges of numerical simulations come from the strong nonlinear coupling between two equations and the requirement to preserve the energy dissipation and mass conservation at the discrete level.
We propose stable and efficient first- and second-order exponential time differencing schemes coupled with the lumped mass finite element method for this model. 
We establish the uniform $L^\infty$ boundedness and error estimates of the fully-discrete solutions through mathematical induction, where the higher-order consistency technique is employed for the first-order scheme. We also prove the preservation of the energy dissipation and mass conservation. 
Numerical experiments demonstrate the convergence rates and energy stability of the proposed methods. Diverse morphological patterns are simulated across different parameter regimes, implying the ability of the methods to accurately capture complex phase transitions and pattern formation.
\end{abstract}



\maketitle

\section{Introduction}\label{sec1}
Diblock copolymers are a class of soft matter formed by two chemically distinct polymer blocks covalently bonded together. 
Through microphase separation, they can self-assemble into a variety of ordered morphologies at nanometer scales \cite{shi2013}. 
Under soft confinement, where the shape of the confining geometry is deformable with the variation of either the internal self-assembly morphology or the external environment, diblock copolymers exhibit more intricate structures with higher tunability \cite{chi2011soft}.
Such properties make them promising for applications in the fields of physics, chemistry, biology, and engineering, such as drug delivery \cite{ref3}, nanoreactors \cite{ref5}, and sensing technologies \cite{ref6}.

Recent years have witnessed substantial progress in both experiments and theoretical simulations for probing block copolymer architectures. On the experimental front, well-established techniques include spray drying \cite{ref8}, self-organized precipitation \cite{ref14}, and the emulsification-solvent evaporation method \cite{ref13}, which enable the fabrication of precisely controlled three-dimensional nanostructures. Parallel developments in theoretical simulations include Monte Carlo simulations \cite{ref7}, self-consistent field theory \cite{ref11}, cell dynamics approaches \cite{ref9,ref10}, and phase-field modeling 
\cite{ref21,ref2,ref17}.
Among these methods, the phase-field approach uses
a continuous order parameter to characterize diffuse
interfaces and to model phase transitions under
nonequilibrium conditions \cite{tang2020}.
This approach governs dynamic evolution through the minimization of a free energy functional, which makes it a particularly effective tool for investigating self-assembly in block copolymers.

In the original energy functional framework, L. Leibler \cite{leibler} employed the mean-field theory to describe the microphase separation of block copolymers. Based on this work, T. Ohta and K. Kawasaki \cite{ref20} proposed a nonlocal energy functional to model the equilibrium morphology, and then Y. Nishiura and I. Ohnishi \cite{ref21} provided a rigorous mathematical analysis. In general, the Ohta-Kawasaki model successfully captures various equilibrium morphologies of block copolymers, such as lamellar, cylindrical, and spherical phases. A significant advancement was made when E. Avalos \cite{ref2} extended the framework to account for frustrated phases of diblock copolymers under three-dimensional soft confinement. This model is capable of simulating both micro- and macro-phase separation in blending systems through an energy functional that incorporates another new order parameter. The resulting multiphase model, known as the Diblock-Copolymer-Homopolymer (DCH) model, exhibits remarkable predictive capability for a wide range of morphological patterns, providing a flexible framework for studying complex polymeric systems. 

Numerous research efforts have been devoted to developing efficient schemes for solving phase-field models. Representative approaches include the fully implicit method \cite{FI}, the linear semi-implicit method \cite{SSI1,SSI2}, convex splitting method \cite{CS1,CS2},
invariant energy quadraticization (IEQ) method \cite{IEQ1,IEQ2}, scalar auxiliary variable (SAV) method \cite{SAV1} and its subsequent variants \cite{SAVvar1,SAVvar2,huang2020highly}. 
For the nonlocal Ohta-Kawasaki equation, B. Benesova \cite{Benesova} proposed a second-order scheme that combines the Fourier--Galerkin spectral method with the implicit midpoint time discretization, establishing the uniform boundedness of numerical
solutions and performing the convergence analysis.
Regarding the soft confined DCH model, the main focus of numerical simulations has been on achieving unconditional energy dissipation. 
Q. Li \cite{liSAV2021} and J. Wu \cite{wuSAV} developed some efficient decoupled second-order SAV schemes, with the latter improving the consistency between the modified energy and the original energy.
Y. Li \cite{liCS} constructed a second-order accurate numerical scheme by integrating a Crank-Nicolson-type temporal method with a nonlinearly stabilized splitting technique.
Other numerical works on this model can be found in \cite{liIEQ, huang2023error}. 
Unfortunately, despite recent progress in numerical methods for the soft confined DCH model, a multicomponent nonlocal phase-field system, few existing schemes preserve both energy stability and solution boundedness. Therefore, it remains necessary to develop efficient schemes that simultaneously guarantee these two essential properties. 

The exponential time differencing (ETD) method \cite{ETD,li2019,fu2022energy},
a temporal integration scheme based on exponential
integrators, has emerged as an effective tool for
accurately capturing the dynamics of phase-field models.
By introducing an appropriate stabilization term,
the energy stability of the scheme can be ensured.
Its principal advantage lies in the exact integration of the stiff linear components, making it particularly suitable for the DCH model with stiff linear terms. 
The computational efficiency of the ETD scheme depends on the evaluation of products between exponential-related matrix functions and vectors, which can typically be accelerated by the Fast Fourier Transform (FFT) \cite{FFT} or other algorithms \cite{2003nineteen}.

In this work, we propose a novel numerical framework for simulating the self-assembly of diblock copolymers under soft confinement, described by the DCH model. Our approach combines the lumped mass finite element method in space with stabilized first- and second-order ETD temporal discretization. 
For the theoretical analysis, we prove that the fully discrete numerical schemes rigorously preserve mass conservation. Then we establish the uniform $L^\infty$ boundedness of solutions and perform convergence analysis under linear constraints on temporal and spatial mesh sizes by induction, where the proof of the first-order scheme requires higher-order consistency analysis. With the help of the $L^\infty$ boundedness of solutions, we derive the discrete energy dissipation law. Finally, we demonstrate the accuracy of our methods through numerical experiments, while revealing several novel morphological patterns for diblock copolymers and offering deep insights into their self-assembly behavior.

The main contributions of this paper include:
\begin{enumerate}
	\item We propose novel first- and second-order ETD schemes combined with the lumped mass finite element method for the DCH model, efficiently handling the stiff linear terms and nonlocal coupling under soft confinement.
	\item We establish the uniform $L^\infty$ boundedness and derive rigorous error estimates for our ETD-RK schemes by combining mathematical induction with a higher-order consistency technique.
	\item We prove that the proposed schemes satisfy the discrete energy dissipation law and mass-conserved property, ensuring long-time numerical stability and structure-preserving properties at the discrete level.
	\item Extensive simulations reveal diverse and novel morphological patterns, demonstrating the capability of our method to capture complex phase transitions in the DCH system.
\end{enumerate}

The paper is organized as follows. In Section \ref{sec2}, we derive the governing equations as the \(H^{-1}\) gradient flow of the free energy functional. The numerical schemes and the theoretical analysis are presented in Sections \ref{sec3} and \ref{sec4}, respectively. Numerical experiments and simulations are shown in Section \ref{sec5}. The paper concludes with a summary in Section \ref{sec6}.

\section{Soft confined DCH phase field model}\label{sec2}
\subsection{Notations}\label{subsec1}

Let \(\Omega=\prod_{i=1}^{d}[-X_i,X_i]\) be a rectangular domain in \(\mathbb{R}^d\) ($d=2,3$). We denote by \((\cdot,\cdot)\) and \(\|\cdot\|\)
the inner product of \(L^2(\Omega)\) and its induced norm, respectively. We define the Sobolev spaces 
		\(L^2_{\mathrm{per}}(\Omega):=\{f\in L^2(\Omega)\ |\,f \text{ is\ } \Omega \text{-periodic} \}\), \(H^1_{\mathrm{per}}(\Omega):=\{f\in H^1(\Omega)\ |\,f \text{ is\ } \Omega \text{-periodic} \}\),
		and \(\mathring{L}^2_{\mathrm{per}}(\Omega):=\{f\in L^2_{\mathrm{per}}(\Omega)\ |\,(f,1)=0\}\). Here, $\Omega$-periodic means $2X_i$-periodic in the 
		$i$-th coordinate direction for each $i=1,\ldots,d$. In addition, \(H^{-1}_{\mathrm{per}}(\Omega)\) is the dual space of \(H^{1}_{\mathrm{per}}(\Omega)\).
		The average of a periodic function \(f\in L^2_{\mathrm{per}}(\Omega)\) is given by
		\begin{equation*}
			\overline{f}:=\dfrac{1}{|\Omega|}\int_{\Omega}f\,d\textit{\textbf{x}}.
		\end{equation*}
		Given \(f,g\in \mathring{L}^2_{\mathrm{per}}(\Omega)\), we can define the inverse Laplacian operator \((-\Delta)^{-1}:\mathring{L}^2_{\mathrm{per}}(\Omega)\rightarrow \mathring{L}^2_{\mathrm{per}}(\Omega)\) as
		\begin{equation*}
			(-\Delta)^{-1}f=u\quad \Leftrightarrow \quad-\Delta u=f.
		\end{equation*}
		Similarly, we write \((-\Delta)^{-1}g=v\). 
		Then the $H^{-1}$ inner product and norm for
		mean-zero periodic functions are defined as follows:
		\begin{equation*}
			(f,g)_{-1}:=(\nabla u,\nabla v),\quad \|f\|_{-1}:=\sqrt{(f,f)_{-1}}.
		\end{equation*}
		More generally,for $d=3$, we introduce the definition of \((-\Delta)^{-\eta},\eta>0\):
		\begin{align*}
			(-\Delta)^{-\eta}f(x_1,x_2,x_3) = \sum_{(k,l,p)\in \mathbb{Z}^3\setminus\{(0,0,0)\}} & \left[ \left(\dfrac{k\pi}{X_1}\right)^2 + \left(\dfrac{l\pi}{X_2}\right)^2 + \left(\dfrac{p\pi}{X_3}\right)^2 \right]^{-\eta} \\
			& \times \hat{f}(k,l,p) e^{\textrm{i}\frac{k\pi}{X_1}x_1} e^{\textrm{i}\frac{l\pi}{X_2}x_2} e^{\textrm{i}\frac{p\pi}{X_3}x_3},
		\end{align*}
		where
		\begin{equation*}
			\hat{f}(k,l,p)=\dfrac{1}{|\Omega|}\int_{\Omega}f(x_1,x_2,x_3)e^{-\textrm{i}\frac{k\pi}{X_1}x_1}e^{-\textrm{i}\frac{l\pi}{X_2}x_2}e^{-\textrm{i}\frac{p\pi}{X_3}x_3}\,d\textit{\textbf{x}}.
		\end{equation*}
		\subsection{Governing equations}
		Avalos \cite{ref2} introduced a dynamical framework for the copolymer/homopolymer system, in which the dynamics evolve to minimize the following energy functional:
		\begin{equation}\label{eq2.1}
			E(u,v)=\int_{\Omega} \left \{ \frac{\epsilon^2_u}{2}|\nabla u|^2+\frac{\epsilon^2_v}{2}|\nabla v|^2+W(u,v)+\frac{
				\sigma}{2}|(-\Delta)^{-\frac{1}{2}}(v-\overline{v})|^2 \right \} d\textit{\textbf{x}},
		\end{equation}
		where
		\begin{equation}\label{eq2.2}
			W(u,v)= \frac{1}{4}(u^2-1)^2+\frac{1}{4}(v^2-1)^2+\alpha uv+\beta uv^2.
		\end{equation}
		Here, the order parameter $u$ represents the macrophase
		separation and takes values in the interval $[-1,1]$
		with endpoints corresponding to a homopolymer-rich
		domain and a diblock copolymer-rich domain.
		The other order parameter \(v\in[-1,1]\) characterizes the microphase separation, where \(v=\pm1\) indicates the two distinct components of the diblock copolymer. 
		The parameters $\epsilon_u$ and $\epsilon_v$ control
		the interfacial thicknesses associated with macrophase
		and microphase separation, respectively.
		And \(W(u,v)\) is a triple-well potential function with coupling parameters \(\alpha,\beta\). 
		The role of $\alpha$ is to govern the interaction preference between the copolymer blocks and the confining surface. When $\alpha=0$, the confining surface has equal affinity for both the A- and B-blocks. 
		When $\alpha\neq0$, this symmetry is broken, and the confining surface exhibits a preferential affinity for one of the two blocks. $\beta$ is a shape parameter, also called the confinement parameter, and affects the free energy depending on the value of $u$, as $v^2\geq0$. In particular, for $\beta<0$, it can control the microphase separation within the domain where $u=1$. 
		In the last term of the energy functional, the nonlocal operator \((-\Delta)^{-1/2}\) accounts for long-range interactions and \(\overline{v}=\frac{1}{|\Omega|}\int_\Omega v~d\textit{\textbf{x}}\) represents the mass ratio. The parameter $\sigma$, which is inversely proportional to the square of the degree of polymerization, quantifies the connectivity between the copolymer's two blocks.
		
		The conserved dynamics are derived as the $H^{-1}$ gradient flow of the energy functional with respect
		to $u$ and $v$ under periodic boundary conditions, as stated below:
		\begin{equation}\label{eq2.3}
			\left\{
			\begin{aligned}
				\tau_u u_t &= \Delta \left( \frac{\delta E}{\delta u} \right) 
				= \Delta \left\{ -\epsilon_u^2\Delta u + (u-1)(u+1)u + \alpha v + \beta v^2 \right\}, \\ 
				\tau_v v_t &= \Delta \left( \frac{\delta E}{\delta v} \right) 
				= \Delta \left\{ -\epsilon_v^2\Delta v + (v-1)(v+1)v + \alpha u + 2\beta vu \right\} 
				- \sigma(v-\overline{v}).
			\end{aligned}
			\right.
		\end{equation}
		Here, \(\tau_u\) and \(\tau_v\)  are mobility constants governing the evolution rates of $u$ and $v$, respectively. 
		It is obvious that the above system satisfy the energy dissipation law
		\begin{equation}\label{eq2.4}
			\dfrac{d}{dt}E(u,v)=-\tau_u\| u_t\|^2_{-1}-\tau_v\| v_t\|_{-1}^2\leq 0
		\end{equation}
		and mass conservation
		\begin{equation}\label{eq2.5}
			\dfrac{d}{dt}\int_{\Omega}u\ d\textit{\textbf{x}}= \dfrac{d}{dt}\int_{\Omega}v\ d\textit{\textbf{x}}= 0.
		\end{equation}

\section{Fully-discrete numerical schemes}\label{sec3}

In this section, we first derive the spatially semi-discrete scheme of the model using the lumped mass finite element method, and then develop fully discrete schemes by the first and second order exponential time differencing (ETD) methods with incorporating stabilizing parameters.
\subsection{Lumped mass finite element method}\label{subsec2}
To derive the weak form, we rewrite equations (\ref{eq2.3}) as
\begin{equation}\label{eq3.11}
	\begin{cases}
		u_t=\dfrac{1}{\tau_u}\Delta \mu_1, \\
		\mu_1 =- \epsilon_u^2\Delta u+(u-1)(u+1)u+\alpha v+\beta v^2,\\ 
		v_t=\dfrac{1}{\tau_v}\Delta \mu_2, \\
		\mu_2 =- \epsilon_v^2\Delta v+(v-1)(v+1)v+\alpha u+2\beta vu +w,\\
		-\Delta w=\sigma(v-\overline{v}). \end{cases}
\end{equation}
Then we consider the weak formulation of the above equations, which reads as follows: find $(u, v)\in H^1(0,T;H^1_{\mathrm{per}}(\Omega))$ and the auxiliary variables $(\mu_1, \mu_2, w )\in L^2(0,T;H^1_{\mathrm{per}}(\Omega))$ such that
\begin{equation} \label{eq3.12}\begin{cases}
		(u_t,\phi )+\dfrac{1}{\tau _u}(\nabla \mu_1,\nabla \phi) =0,\\
		(\mu_1,p) =\epsilon_u^2(\nabla u,\nabla p)+(f_1(u,v),p),\\ 
		(v_t,\psi )+\dfrac{1}{\tau _v}(\nabla \mu_2,\nabla \psi) =0,\\
		(\mu_2,q) =\epsilon_v^2(\nabla v,\nabla q)+(f_2(u,v),q)+(w,q),\\
		(\nabla w,\nabla \theta)=\sigma (v-\overline{v},\theta).  \end{cases} \end{equation}
for any \( \phi,\psi,p,q,\theta\in H^1_{\mathrm{per}}(\Omega)\) and almost every $t\in [0,T]$, where \(f_1(u,v)=(u-1)(u+1)u+\alpha v +\beta v^2,\,f_2(u,v)=(v-1)(v+1)v+\alpha u+2\beta uv.\)

Let $\mathcal{T}_h$ be a uniform simplicial mesh
of $\Omega$, obtained by dividing each square of
a uniform Cartesian grid into two triangles along
the same diagonal in 2D, or each cube into six
tetrahedra sharing the same body diagonal in 3D.
Here, $h$ denotes the Cartesian grid spacing.
The nodes of the mesh are denoted by $P_i,i=1,2,...,N$.
Then we construct a finite-dimensional linear Lagrange
finite element space \(V_h^{\mathrm{per}}\subset  H_{\mathrm{per}}^1(\Omega)\), 
\[V_h^{\mathrm{per}}:=\{a\in H_{\mathrm{per}}^1(\Omega):a~\text{is piecewise linear on each}~ T\in \mathcal{T}_h\},\]
or written as:
\[V_h^{\mathrm{per}}:=\text{span}\{\xi_j~|~j=1,2,...,N\},\]
where $\{\xi_j\}_{j=1}^N$ are the Lagrange nodal basis functions and have the property $\xi_j(P_i)=\delta_{i,j}$, with
$\delta_{i,j}$ denoting the Kronecker Delta symbol.

The standard finite element method results in a non-diagonal mass matrix, so that the discrete Laplace operator is not self-adjoint with respect to the standard inner product. This leads to difficulties in the theoretical analysis.
To overcome this challenge, we employ the lumped mass finite element method. This approach transforms the mass matrix into a diagonal matrix while preserving the negative semi-definite symmetric properties of the discrete Laplace operator, see \cite{yuan2022,zh}.

Having established these preliminaries, we now introduce the inner product of the lumped mass method.
For each element \(T\in\mathcal{T}_h\), let \(P_{T,j}\)(\(j=1,2,\ldots,d+1\)) denote its vertices. We define the following quadrature rule on \(T\):
$$Q_{T,h}(f):=\frac{|T|}{d+1}\sum_{j=1}^{d+1}f(P_{T,j})\approx \int_T f\,d\textit{\textbf{x}},$$
which provides an approximation to the integral of \(f\) over \(T\).
By summing the local quadrature rules over all elements \(T\in\mathcal{T}_h\), we obtain 
$$Q_{\Omega,h}(f):=\sum_{T\in\mathcal{T}_h}Q_{T,h}(f)\approx \int_\Omega f\,d\textit{\textbf{x}}.$$
Based on this, we define the discrete inner product and the associated norm on \(V_h^{\mathrm{per}}\) by
$$(\Gamma,\chi)_h:=Q_{\Omega,h}(\Gamma\chi),
\qquad
\|\chi\|_h:=\sqrt{(\chi,\chi)_h},$$ for any \(\Gamma,\chi\in V_h^{\mathrm{per}}\).
Thus, the semi-discrete problem is to find \(u_h,v_h,\mu_{1h},\mu_{2h},w_h\in V^{\mathrm{per}}_h\), 
\begin{equation}\label{eq3.13}
	\begin{cases}
		({u_h}_t,\phi )_h+\dfrac{1}{\tau _u}(\nabla \mu_{1h},\nabla \phi) =0,\\
		(\mu_{1h},p)_h =\epsilon_u^2(\nabla u_h,\nabla p)+(f_1(u_h,v_h),p)_h,\\ 
		({v_h}_t,\psi )_h+\dfrac{1}{\tau _v}(\nabla \mu_{2h},\nabla \psi) =0,\\
		(\mu_{2h},q)_h =\epsilon_v^2(\nabla v_h,\nabla q)+(f_2(u_h,v_h),q)_h+(w_h,q)_h,\\
		(\nabla w_h,\nabla \theta)=\sigma (v_h-\overline{v}_h,\theta)_h,  
	\end{cases} 
\end{equation} 
for any \(\phi,\psi,p,q,\theta\in V_h^{\mathrm{per}}.\)

To formulate the algebraic systems, we take $\phi,\, \psi,\, p, \,q, \,\theta$ as  basis functions $\{\xi_j\}_{j=1}^N$, and express the trial functions as
\[u_h=\sum\limits_{i=1}^{N}u_i\xi_i,\  v_h=\sum\limits_{i=1}^{N}v_i\xi_i, \ \mu_{1h}=\sum\limits_{i=1}^{N}{\mu_{1}}_i\xi_i, \ \mu_{2h}=\sum\limits_{i=1}^{N}{\mu_{2}}_i\xi_i,\ 
w_h=\sum\limits_{i=1}^{ N}w_i\xi_i, \]
where \(u_i,\,v_i,\,w_i,\,{\mu_{1}}_i,\,{\mu_{2}}_i\) are time-dependent coefficients.
We then define the nodal vectors and the nonlinear vectors as
\[\textbf{U}=(u_1,...,u_N)^T,\quad\textbf{V}=(v_1,...,v_N)^T ,\]
\[f_1[\textbf{U},\textbf{V}]=(f_1(u_1,v_1),...,f_1(u_N,v_N))^T,\quad f_2[\textbf{U},\textbf{V}]=(f_2(u_1,v_1),...,f_2(u_N,v_N))^T,\]
\[W[\mathbf U,\mathbf V]
=
\left(
W(u_1,v_1),\ldots,W(u_N,v_N)
\right)^T.
\]
The mean value of the finite element function \(v_h\) is denoted by
\[\overline{\textbf{V}}=\overline{v}_h=\dfrac{1}{|\Omega|}\int_{\Omega}\sum_{i=1}^Nv_i\xi_i\ d\textit{\textbf{x}}.\]
For the matrix representation, the stiffness matrix and the mass matrix are given by
\[[A]_{i,j}=(\nabla\xi_{j}, \nabla\xi_i ),\quad [M]_{i,j}=(\xi_{j}, \xi_i )_h,\]
and it can be easily confirmed that
\[[M]_{i,i}=(\xi_i,\xi_i)_h=\int_{\Omega}\xi_i\ d\textit{\textbf{x}},\quad [M]_{i,j}=(\xi_j,\xi_i)_h=0,\ \text{if}\ \ i\neq j.\]
For the above uniform mesh with periodic boundary
conditions, we have $M=h^dI$.
Finally, by eliminating the auxiliary variables, we obtain
the following matrix form for the subsequent time discretization:
\begin{equation}\label{eq3.1}
	\textbf{U}_t+\frac{\epsilon_u^2}{\tau_u}M^{-1}AM^{-1}A\textbf{U}=-\frac{1}{\tau_u}M^{-1}Af_1[\textbf{U},\textbf{V}],
\end{equation}
\begin{equation}\label{eq3.2}
	\textbf{V}_t+\dfrac{\epsilon_v^2}{\tau_v}M^{-1}AM^{-1}A\textbf{V}=-\dfrac{1}{\tau_v}M^{-1}Af_2[\textbf{U},\textbf{V}]-\dfrac{\sigma}{\tau_v}(\textbf{V}-\overline{\textbf{V}}).
\end{equation}
\begin{remark}
	The matrix $-M^{-1}A$ corresponds precisely to the discrete Laplace operator $\Delta_h$ defined in \eqref{Lap}; its self-adjointness and negative semi-definiteness will be stated in Section 4.1.
\end{remark}

\subsection{Exponential time differencing method}
For the sake of the stability of time-stepping schemes, we introduce stabilizing parameters \(\kappa_1,\,\kappa_2\) \cite{li2019} and define
\[
\begin{aligned}
	L_{1\kappa} & = \dfrac{\epsilon_u^2}{\tau_u}M^{-1}AM^{-1}A+\kappa_1 M^{-1}A,\quad L_{2\kappa}= \dfrac{\epsilon_v^2}{\tau_v}M^{-1}AM^{-1}A+\kappa _2M^{-1}A, \\
	N_{1\kappa}[\textbf{U},\textbf{V}] & =-\frac{1}{\tau_u}M^{-1}Af_1[\textbf{U},\textbf{V}]+\kappa_1 M^{-1}A\textbf{U},\\
	\ N_{2\kappa}[\textbf{U},\textbf{V}] & =-\frac{1}{\tau_v}M^{-1}Af_2[\textbf{U},\textbf{V}]-\frac{\sigma}{\tau_v}(\textbf{V}-\overline{\textbf{V}})+\kappa_2 M^{-1}A\textbf{V}.
\end{aligned}
\]
Then we rewrite the algebraic systems (\ref{eq3.1})-(\ref{eq3.2}) as follows:
\begin{equation}\label{eq3.3}
	\frac{d\textbf{U}}{d t}+L_{1\kappa}\textbf{U}=N_{1\kappa}[\textbf{U},\textbf{V}],\quad \frac{d\textbf{V}}{d t}+L_{2\kappa}\textbf{V}=N_{2\kappa}[\textbf{U},\textbf{V}].
\end{equation}
With a positive integer $M_t$ and temporal step $\Delta t = T/M_t$, we set $t_m = m\Delta t$ ($0 \leq m \leq M_t$). 
Applying the variation-of-constants formula, we derive the exact integral representations
\begin{equation}
	\begin{aligned}\label{eq3.4}
		\textbf{U}(t_{m+1})&=e^{-\Delta t L_{1\kappa}}\textbf{U}(t_m)+\int_0^{\Delta t}e^{-(\Delta t-s)L_{1\kappa}}N_{1\kappa}[\textbf{U}(t_m+s),\textbf{V}(t_m+s)]\ d s,\\
		\textbf{V}(t_{m+1})&=e^{-\Delta t L_{2\kappa}}\textbf{V}(t_m)+\int_0^{\Delta t}e^{-(\Delta t-s)L_{2\kappa}}N_{2\kappa}[\textbf{U}(t_m+s),\textbf{V}(t_m+s)]\ d s,
	\end{aligned}
\end{equation}
for \(m=0,1,...,M_t-1\).

To develop ETD schemes from (\ref{eq3.4}), we will approximate the nonlinear part by low-degree polynomials in \(s\in(0,\Delta t)\) and then perform exact integration of the resulting expressions.
We use $\mathbf{U}^m,\mathbf{V}^m$ to approximate $\mathbf{U}(t_m),\mathbf{V}(t_m)$, respectively, with $\mathbf{U}^0$ and $\mathbf{V}^0$ given by the nodal values of $u_e(0)$ and $v_e(0)$. By defining the $\phi$-functions
\[\phi_{-1}(a)=e^{-a},\quad\phi_0(a)=\frac{1-e^{-a}}{a},\quad\phi_1(a)=\frac{a-1+e^{-a}}{a^2},\quad a\neq0,\]
we present the fully discrete numerical schemes as follows.

\textbf{Case 1}.
Approximating \(N_{1\kappa}[\textbf{U}(t_m+s),\textbf{V}(t_m+s)],\,N_{2\kappa}[\textbf{U}(t_m+s),\textbf{V}(t_m+s)]\) by the constants \(N_{1\kappa}[\textbf{U}(t_m),\textbf{V}(t_m)]\) and \(N_{2\kappa}[\textbf{U}(t_m),\textbf{V}(t_m)]\), we obtain the first-order ETD scheme:
\begin{equation}\label{eq3.5}
	\textbf{U}^{m+1}=\phi_{-1}(\Delta t L_{1\kappa})\textbf{U}^m+\Delta t \phi_0(\Delta tL_{1\kappa})N_{1\kappa}[\textbf{U}^m,\textbf{V}^m],
\end{equation}
\begin{equation}\label{eq3.6}
	\textbf{V}^{m+1}=\phi_{-1}(\Delta t L_{2\kappa})\textbf{V}^m+\Delta t \phi_0(\Delta tL_{2\kappa})N_{2\kappa}[\textbf{U}^m,\textbf{V}^m],
\end{equation}
for $m = 0,1,...,M_t-1$.

\textbf{Case 2}.
Approximating $N_{1\kappa}[\textbf{U}(t_m+s),\textbf{V}(t_m+s)]$, $N_{2\kappa}[\textbf{U}(t_m+s),\textbf{V}(t_m+s)]$ by linear interpolation based on $N_{1\kappa}[\textbf{U}(t_m),\textbf{V}(t_m)]$, $N_{1\kappa}[\textbf{U}(t_{m+1}),\textbf{V}(t_{m+1})]$ and $N_{2\kappa}[\textbf{U}(t_m),\textbf{V}(t_m)]$, $N_{2\kappa}[\textbf{U}(t_{m+1}),\textbf{V}(t_{m+1})]$, we obtain the second-order ETD Runge-Kutta scheme:
\begin{equation}\label{eq3.9}
	\begin{aligned}
		\textbf{U}^{m+1}=\phi_{-1}(\Delta t L_{1\kappa})\textbf{U}^m+\Delta t\Big\{ (\phi_0-\phi_1)&(\Delta tL_{1\kappa})N_{1\kappa}[\textbf{U}^m,\textbf{V}^m]\\&+\phi_1(\Delta t L_{1\kappa})N_{1\kappa}[\widetilde{\textbf{U}}^{m+1},\widetilde{\textbf{V}}^{m+1}]\Big\},
	\end{aligned}
\end{equation}
\begin{equation}\label{eq3.10}
	\begin{aligned}
		\textbf{V}^{m+1}=\phi_{-1}(\Delta t L_{2\kappa})\textbf{V}^m+\Delta t\Big\{ (\phi_0-\phi_1)&(\Delta tL_{2\kappa})N_{2\kappa}[\textbf{U}^m,\textbf{V}^m]\\&+\phi_1(\Delta t L_{2\kappa})N_{2\kappa}[\widetilde{\textbf{U}}^{m+1},\widetilde{\textbf{V}}^{m+1}]\Big\},
	\end{aligned}
\end{equation}
for $m = 0, \, ...,\,M_t-1$,
where
$\widetilde{\textbf{U}}^{m+1}$ and $\widetilde{\textbf{V}}^{m+1}$ are obtained using
the ETD1 scheme.

\section{Analysis on stability and convergence}\label{sec4}
In this section, we present the theoretical analysis of the proposed schemes. We first introduce some definitions and preliminary lemmas in Section 4.1. Then, we prove the mass conservation property in Section 4.2 and establish the convergence results together with the uniform $L^\infty$ boundedness of the numerical solutions in Section 4.3. Finally, we give the energy dissipation law in Section 4.4.
\subsection{Preliminary lemmas}
Prior to the lemmas, we first introduce several essential definitions.
Given vectors $\mathbf{U}=(u_1,...,u_N)^T$ and $\mathbf{V}=(v_1,...,v_N)^T$, we define the discrete inner product and norms as:
$$
(\mathbf{U}, \mathbf{V})_h:=M\mathbf{ U} \cdot \mathbf{V} ,\quad\|\mathbf{U}\|_h:=\sqrt{(\mathbf{U}, \mathbf{U})_h\ }\ ,\quad\|\mathbf{U}\|_{\infty}:=\max_{i=1,...,N}|u_i|,
$$ where $M$ is the mass matrix. 
Let $\mathring{V}_h^{\mathrm{per}}:=\{v_h\in V_h^{\mathrm{per}}\, |\,(v_h,1)=0\}$ denote the mean-zero function space. The discrete Laplacian operator $\Delta_h: V_h^{\mathrm{per}} \rightarrow \mathring{V}_h^{\mathrm{per}}$ is defined as follows \cite{yuan2022}: for any $v_h \in V_h^{\mathrm{per}}$, $\Delta_h v_h \in \mathring{V}_h^{\mathrm{per}}$ denotes the unique solution to the problem
\begin{equation}\label{Lap}
	\left(\Delta_h v_h, \chi\right)_h=-\left(\nabla v_h, \nabla \chi\right), \quad \forall \chi \in V_h^{\mathrm{per}}.
\end{equation}
Obviously, $\Delta_h$ is self-adjoint and negative semi-definite on $V_h^{\mathrm{per}}$ and negative definite on $\mathring{V}_h^{\mathrm{per}}$. And thus, the matrix $-M^{-1}A$ is symmetric and negative semi-definite.
Then we define the discrete $H^{-1}$ norm $\|\cdot\|_{-1,\,h}$ as \cite{yuan2022}:
$$
\left\|v_h\right\|_{-1,\,h}:=\sqrt{\left(v_h,\left(-\Delta_h\right)^{-1} v_h\right)_h}, \quad \forall v_h \in \mathring{V}_h^{\mathrm{per}}.
$$

\begin{lemma}\label{le1} 
	Let $\mathbf{V}$ denote the vector of nodal values of $v_h\in V_h^{\mathrm{per}}$ on the grid points. Then $$\left\|v_h\right\|_h=\|\mathbf{V}\|_h \sim\left\|v_h\right\|,\quad\|\mathbf{V}\|_{\infty}=\|v_h\|_{L^{\infty}}, $$ 
	where $\sim$ represents the equivalence between norms.
\end{lemma}

\begin{lemma}\textup{(see \cite{li2019})} \label{le2}  
	Let $\phi$ be defined on the spectrum of a diagonalisable matrix $Q \in \mathbb{C}^{n \times n}$, that is, the values \(\{\phi\left(\lambda_i\right)\}_{i=1}^n\) exist, where $\left\{\lambda_i\right\}_{i=1}^n$ are the eigenvalues of $Q$. Then
	\\
	(i) $\phi(Q)$ commutes with $Q$;\\
	(ii) $\phi\left(Q^T\right)=\phi(Q)^T$;\\
	(iii) the eigenvalues of $\phi(Q)$ are $\left\{\phi\left(\lambda_i\right)\right\}_{i=1}^n$.
\end{lemma}

\begin{lemma}\label{le3}
	(i) For any $a>0$, the following inequalities hold:
	$$
	\begin{aligned}
		& 0<(1+a) \phi_{-1}(a)<1, \quad\quad 1<(1+a) \phi_0(a)<\sqrt{2}, \\
		& \frac{1}{2}<(1+a) \phi_1(a)<1, \quad\quad 0<(1+a)\left[\phi_0(a)-\phi_1(a)\right]<1.
	\end{aligned}
	$$
	(ii) For any $a\geq0$ and $\tau>0$, it holds that
	 \begin{equation*}
        0<(1+a\tau)\int_0^\tau
        e^{-2a(\tau-s)}\,ds\leq\tau.
    \end{equation*}
\end{lemma} 

\begin{lemma}\textup{(Discrete inverse inequality, see \cite{li2019})}\label{le4}. For any $v_h \in V_h^{\mathrm{per}}$, it always holds that
	$$
	\|v_h\|_{L^\infty} \leq C_{\text {inv }} h^{-1}\|v_h\|_h \quad  \text { (in 2D case) },
	$$
	or
	$$
	\|v_h\|_{L^\infty} \leq C_{inv} h^{-\frac{3}{2}}\|v_h\|_h \quad  \text { (in 3D case) },
	$$
	where $C_{i n v}>0$ is a constant independent of $h$.
\end{lemma} 

\subsection{Discrete mass conservation}
\begin{theorem}\label{t1}The ETD1 and ETDRK2 schemes are both mass conservative in the discrete sense, that is,
	\[(u_h^{m+1}-u_h^{m},1)=0,\quad (v_h^{m+1}-v_h^{m},1)=0,\quad 0\leq m\leq M_t-1.\]
\end{theorem}
\begin{proof}
We only consider the ETDRK2 scheme while the proof of the ETD1 scheme is naturally contained within this framework. 
	
By subtracting $\textbf{U}^m$ from both sides of equation (\ref{eq3.9}) in the ETDRK2 scheme, we obtain
	\begin{align*}
		\textbf{U}^{m+1}-\textbf{U}^{m}
		&=(e^{-\Delta t L_{1\kappa}}-I)(\textbf{U}^m- L_{1\kappa}^{-1}N_{1\kappa}[\textbf{U}^{m},\textbf{V}^{m}])\\
		&\quad +(\Delta tL_{1\kappa}^2)^{-1}(\Delta t L_{1\kappa}-I+e^{-\Delta t L_{1\kappa}})(N_{1\kappa}[\widetilde{\textbf{U}}^{m+1},\widetilde{\textbf{V}}^{m+1}]-N_{1\kappa}[\textbf{U}^m,\textbf{V}^m]).
	\end{align*}
	Taking the discrete inner product of the above equation with the vector \(\textbf{1}\), using the self-adjointness of $L_{1\kappa}$, and noting the Taylor expansions 
	\[e^{-\Delta t L_{1\kappa}}-I=-\Delta t L_{1\kappa}+\dfrac{1}{2!}(-\Delta t L_{1\kappa})^2+...+\dfrac{1}{n!}(-\Delta t L_{1\kappa})^n+...,\]
	\[\ ({ \Delta t L_{1\kappa}})^{-1}(\Delta t L_{1\kappa}-I+e^{-\Delta t L_{1\kappa}})=-\dfrac{1}{2!}(-\Delta t L_{1\kappa})-\dfrac{1}{3!}(-\Delta t L_{1\kappa})^2-...-\dfrac{1}{n!}(-\Delta t L_{1\kappa})^{n-1}-...,\]
	we obtain
	\((u_h^{m+1}-u_h^{m},1)=(\textbf{U}^{m+1}-\textbf{U}^{m},\textbf{1})_h=0.\)
	Similarly, 
	\((v_h^{m+1}-v_h^{m},1)=0\).
\end{proof}
\subsection{Convergence analysis and $L^\infty$ boundedness}
In this subsection, we will establish the $L^\infty$ boundedness and the convergence of the numerical solutions of ETD1 and ETDRK2 schemes through mathematical induction. It is worth noting that the analysis for ETD1, which differs from the second-order scheme, incorporates higher-order consistency analysis to relax the constraints on the temporal and spatial step sizes.
The proof is presented for the 2D case, while the 3D case is similar.

Owing to the smoothness of $u_e$ and $v_e$, we define
$$B:=\max\{\|u_e\|_{L^\infty(\Omega\times[0,T])},~
\|v_e\|_{L^\infty(\Omega\times[0,T])}\}+1.$$
Let $\Pi_h$ denote the Lagrange interpolation operator, and let $I^h$ be the operator that maps a function on $\Omega$ to the vector of its nodal values on the mesh. Accordingly, we set 
$\mathbf{U}_e(t) := I^h u_e(t)$ and $\mathbf{V}_e(t) := I^h v_e(t)$.

\subsubsection{Analysis of the first-order scheme}
The interpolation theorem and Lemma \ref{le1} give
$$\|\Pi_hu_e(t_{m+1})-u_e(t_{m+1})\|=\ \mathcal{O}(h^2),\quad\|u_h^{m+1}-\Pi_hu_e(t_{m+1})\|\sim\|\textbf{U}^{m+1}-\textbf{U}_e(t_{m+1})\|_h,$$
where $u_h^{m+1},~\Pi_hu_e(t_{m+1}) \in {V}_h^{\mathrm{per}}$. 
By the triangle inequality
$$\|u_h^{m+1}-u_e(t_{m+1})\|\leq \|u_h^{m+1}-\Pi_hu_e(t_{m+1})\|+\|\Pi_hu_e(t_{m+1})-u_e(t_{m+1})\|,$$ 
we only need to prove that $$\|\textbf{U}^{m+1}-\textbf{U}_e(t_{m+1})\|_h=\mathcal{O}(\Delta t+h^2).$$
Then the error estimates for $\|v_h^{m+1}-v_e(t_{m+1})\|$ can be derived similarly.

\begin{theorem}\label{t2}\textup{ (Error estimate for ETD1)}
	Suppose that the exact solutions $u_e,v_e$ of the model (\ref{eq2.3}) are smooth enough and $\{u_h^m\}_{0\leq m\leq M_t}$, $\{v_h^m\}_{0
		\leq m\leq M_t}$ are solutions of the ETD1 scheme. If $\Delta t$ and $h$ are sufficiently small and under the linear refinement constraint $\Delta t\leq C'h$ with $C'>0$ any fixed constant, we have the error estimates and the uniform $L^\infty$ boundedness
	$$\|u_h^m-u_e(t_m)\|\leq C(\Delta t+h^2),\quad\|u_h^m\|_{L^\infty}\leq B,\quad 0\leq m \leq M_t,$$
	$$\|v_h^m-v_e(t_m)\|\leq C(\Delta t+h^2),\quad \|v_h^m\|_{L^\infty}\leq B,\quad0\leq m \leq M_t,$$
	where the constant $C>0$ is independent of $\Delta t$ and $h$.
\end{theorem}

\begin{proof}
We prove it by induction. We first assume that the numerical solutions $u_h^k$, $v_h^k$, $k=0,1,...,m$ are $L^\infty$-bounded by $B$, i.e.,
	\begin{equation}\label{bound}
		\|u_h^k\|_{L^\infty}=\|\textbf{U}^k\|_{\infty}\leq B,\quad\|v_h^k\|_{L^\infty}=\|\textbf{V}^k\|_{\infty}\leq B,\quad 0\leq k\leq m, 
	\end{equation}
	Now we derive the error estimates and the $L^\infty$ boundedness for $k=m+1$. The procedure consists of two steps.
	
	\vspace{2mm}
	\noindent\textbf{Step 1: Higher-order consistency analysis}
	\vspace{2mm}
	
	The scheme (\ref{eq3.5})-(\ref{eq3.6}) is equivalent to finding 
	$\textbf{U}^{m+1}=\textbf{W}_1(\Delta t)$ and $\textbf{V}^{m+1}=\textbf{W}_2(\Delta t)$ with $\textbf{W}_1$ and $\textbf{W}_2$ satisfying
	\begin{equation}\label{eq4.7}
		\begin{cases} 
			\dfrac{d\textbf{W}_1(s)}{ds}+L_{1\kappa}\textbf{W}_1(s)=N_{1\kappa}[\textbf{U}^m,\textbf{V}^m], \quad s\in[0,\Delta t],\\
			\textbf{W}_1(0)=\textbf{U}^m,
		\end{cases}
	\end{equation}
	and
	\begin{equation}\label{eq4.8}
		\begin{cases} 
			\dfrac{d\textbf{W}_2(s)}{ds}+L_{2\kappa}\textbf{W}_2(s)=N_{2\kappa}[\textbf{U}^m,\textbf{V}^m], \quad s\in[0,\Delta t],\\
			\textbf{W}_2(0)=\textbf{V}^m.
		\end{cases}
	\end{equation}
	Define $\textbf{W}_{1e}(s)=\textbf{U}_e(t_m+s)$ and $\textbf{W}_{2e}(s)=\textbf{V}_e(t_m+s)$ for $s\in[0,\Delta t]$, satisfying
	\begin{equation*}
		\begin{cases} 
			\dfrac{d\textbf{W}_{1e}(s)}{ds}+L_{1\kappa}\textbf{W}_{1e}(s)=N_{1\kappa}[\textbf{U}_e(t_m),\textbf{V}_e(t_m)]+R_{1m}^{(1)}(s), \\
			\textbf{W}_{1e}(0)=\textbf{U}_{e}(t_m),
		\end{cases}
	\end{equation*}
	\begin{equation*}
		\begin{cases} 
			\dfrac{d\textbf{W}_{2e}(s)}{ds}+L_{2\kappa}\textbf{W}_{2e}(s)=N_{2\kappa}[\textbf{U}_e(t_m),\textbf{V}_e(t_m)]+R_{2m}^{(1)}(s), \\
			\textbf{W}_{2e}(0)=\textbf{V}_{e}(t_m),
		\end{cases}
	\end{equation*}
	where $R_{1m}^{(1)}(s)$ and $R_{2m}^{(1)}(s)$ are truncation errors
	\begin{align*}
		R_{1m}^{(1)}(s)=&-\dfrac{\epsilon_u^2}{\tau_u}I^h\Delta ^2u_e(t_m+s)+\frac{\epsilon_u^2}{\tau_u}(M^{-1}A)^2\textbf{U}_e(t_m+s)+\frac{1}{\tau_u}M^{-1}Af_1[\textbf{U}_e(t_m),\textbf{V}_e(t_m)]\\
		&+\frac{1}{\tau_u}I^h\Delta f_1(u_e(t_m+s),v_e(t_m+s))-\kappa_{1}M^{-1}A\textbf{U}_e(t_m)+\kappa_1M^{-1}A\textbf{U}_e(t_m+s),\\
		R_{2m}^{(1)}(s)=&-\dfrac{\epsilon_v^2}{\tau_v}I^h\Delta ^2v_e(t_m+s)+\frac{\epsilon_v^2}{\tau_v}(M^{-1}A)^2\textbf{V}_e(t_m+s)+\frac{1}{\tau_v}M^{-1}Af_2[\textbf{U}_e(t_m),\textbf{V}_e(t_m)]\\
		&+\frac{1}{\tau_v}I^h\Delta f_2(u_e(t_m+s),v_e(t_m+s))-\kappa_{2}M^{-1}A\textbf{V}_e(t_m)+\kappa_2M^{-1}A\textbf{V}_e(t_m+s)\\ 
		&-\dfrac{\sigma}{\tau_v}
		(\textbf{V}_e(t_m+s)-\overline{\textbf{V}}_e(t_m+s))+\dfrac{\sigma}{\tau_v}(\textbf{V}_e(t_m)-\overline{\textbf{V}}_e(t_m))+\frac{\sigma}{\tau_v}I^h\overline{v}_e(t_m+s)\\
		&-\frac{\sigma}{\tau_v}\overline{\textbf{V}}_e(t_m+s).
	\end{align*}
	We note that $R_{1m}^{(1)}(s)$ and $R_{2m}^{(1)}(s)$ satisfy
	\[\underset{0\leq m\leq M_t-1}{\max}\ \ \underset{s\in[0,\Delta t]}{\sup}\Big\{\|R_{1m}^{(1)}(s)\|_h,~\|R_{2m}^{(1)}(s)\|_h \Big\} \ \leq C_1(\Delta t+h^2),\]
	with $C_1$ depending on the exact solutions $u_e,~v_e$ and the parameters in $\mathcal{S}=\{\epsilon_u,~\epsilon_v,~\tau_u,~\tau_v,~$\\$\kappa_1,~\kappa_2,~\alpha,~\beta,~\sigma,~|\Omega|,~T\}$.
	
	Then, the exact solutions $u_e$ and $v_e$ satisfy the space-discrete equations by Taylor expansion in time
	\begin{equation}\label{eq4.1}
		\frac{d\textbf{U}_{e}(t)}{dt}+L _{1\kappa}\textbf{U}_{e}(t)=N_{1\kappa}[\textbf{U}_e(t_m),\textbf{V}_e(t_m)]+\Delta t I^h g_1+\mathcal{O}\left((\Delta t)^2+h^2\right),
	\end{equation}
	\begin{equation}\label{eq4.2}
		\frac{d \textbf{V}_{e}(t)}{d t}+L_{2\kappa} \textbf{V}_{e}(t)=N_{2\kappa}[\textbf{U}_e(t_m),\textbf{V}_e(t_m)]+\Delta t  I^h g_2+\mathcal{O}\left((\Delta t)^2+h^2\right), 
	\end{equation} 
	where the functions $g_1(x, ~y, ~t)$ and $g_2(x, ~y, ~t)$ are smooth enough and depend only on the partial derivatives of $u_e,\,v_e$. Then we define the temporal correction functions $\textbf{U}_{\Delta t}$ and $\textbf{V}_{\Delta t}$ by solving the following ODE systems
	\begin{equation}
		\begin{aligned}\label{eq4.3}
		\frac{d \textbf{U}_{\Delta t}}{d t}+L_{1\kappa} \textbf{U}_{\Delta t} &= -\dfrac{1}{\tau_u}M^{-1}A\dfrac{\partial f_1}{\partial \textbf{U}}[\textbf{U}_e,\textbf{V}_e]\textbf{U}_{\Delta t} -\dfrac{1}{\tau_u}M^{-1}A\dfrac{\partial f_1}{\partial \textbf{V}}[\textbf{U}_e,\textbf{V}_e]\textbf{V}_{\Delta t}\\ &\quad+\kappa_1 M^{-1}A\textbf{U}_{\Delta t} -I^h g_1, \\
	    \end{aligned}
    \end{equation}
	\begin{equation}\label{eq4.4}
		\begin{aligned}
		\frac{d  \textbf{V}_{\Delta t}}{d t}+L_{2\kappa} \textbf{V}_{\Delta t} &= -\dfrac{1}{\tau_v}M^{-1}A\dfrac{\partial f_2}{\partial \textbf{U}}[\textbf{U}_e,\textbf{V}_e]\textbf{U}_{\Delta t} -\dfrac{1}{\tau_v}M^{-1}A\dfrac{\partial f_2}{\partial \textbf{V}}[\textbf{U}_e,\textbf{V}_e]\textbf{V}_{\Delta t}\\ &\quad +\kappa_2 M^{-1}A\textbf{V}_{\Delta t} -\dfrac{\sigma}{\tau_v}(\textbf{V}_{\Delta t}-\overline{\textbf{V}}_{\Delta t})-I^h g_2, 
	    \end{aligned}
    \end{equation}
	subject to $\textbf{U}_{\Delta t}(0)=\textbf{0}$ and $\textbf{V}_{\Delta t}(0)=\textbf{0}$. Obviously, existence and uniqueness of the solutions of the above systems are straightforward and $\textbf{U}_{\Delta t},\,\textbf{V}_{\Delta t}$ depend only on $u_e,\,v_e$.
	
	Multiplying equation (\ref{eq4.3}) by $\Delta t$ and adding it to equation (\ref{eq4.1}), while defining
	$$\widehat{\textbf{U}}= \textbf{U}_e+\Delta t \textbf{U}_{\Delta t},~\widehat{\textbf{V}}=\textbf{V}_e+\Delta t\textbf{V}_{\Delta t},$$
	we then obtain
	$$\frac{d \widehat{\textbf{U}}}{d t}+L_{1\kappa} \widehat{\textbf{U}}=N_{1\kappa}[\widehat{\textbf{U}}(t_m),\widehat{\textbf{V}}(t_m)]+\mathcal{O}\left((\Delta t)^2+h^2\right), $$
	by the fact
	\begin{equation*}\begin{aligned}
			f_1[\widehat{\textbf{U}}(t_m),\widehat{\textbf{V}}(t_m)]&=f_1[\textbf{U}_e(t_m),\textbf{V}_e(t_m)]+ \Delta t \dfrac{\partial f_1}{\partial \textbf{U}}[\textbf{U}_e(t_m),\textbf{V}_e(t_m)]\textbf{U}_{\Delta t}(t_m)\\
			&\quad\quad+ \Delta t\dfrac{\partial f_1}{\partial \textbf{V}}[\textbf{U}_e(t_m),\textbf{V}_e(t_m)]\textbf{V}_{\Delta t}(t_m)+\mathcal{O}\left((\Delta t)^2\right).
		\end{aligned}
	\end{equation*}
	Similarly, multiplying (\ref{eq4.4}) by $\Delta t$ and adding the result with (\ref{eq4.2}) give
	$$
	\frac{d \widehat{\textbf{V}}}{d t}+L_{2\kappa} \widehat{\textbf{V}}=N_{2\kappa}[\widehat{\textbf{U}}(t_m),\widehat{\textbf{V}}(t_m)]+\mathcal{O}\left((\Delta t)^2+h^2\right).
	$$
	Then we define functions $\widehat{\textbf{W}}_1(s)=\widehat{\textbf{U}}\left(t_m+s\right)$ and $\widehat{\textbf{W}}_2(s)=\widehat{\textbf{V}}\left(t_m+s\right)$, which satisfy
	\begin{equation}\label{eq4.5}
		\left\{\begin{array}{l}
			\dfrac{d\widehat{\textbf{W}}_1(s)}{ds}+L_{1\kappa} \widehat{\textbf{W}}_1(s)=N_{1\kappa}[\widehat{\textbf{U}}(t_m),\widehat{\textbf{V}}(t_m)]+\widehat{R}^{(1)}_{1m}(s),\\
			\widehat{\textbf{W}}_1(0)=\widehat{\textbf{U}}\left(t_m\right),
		\end{array}\right.
	\end{equation}
	\begin{equation}\label{eq4.6}
		\left\{\begin{array}{l}
			\dfrac{d \widehat{\textbf{W}}_2(s)}{d s}+L_{2\kappa} \widehat{\textbf{W}}_2(s)=N_{2\kappa}[\widehat{\textbf{U}}(t_m),\widehat{\textbf{V}}(t_m)]+\widehat{R}^{(1)}_{2m}(s), \\
			\widehat{\textbf{W}}_2(0)=\widehat{\textbf{V}}\left(t_m\right).
		\end{array}\right.
	\end{equation}
	Here, $\widehat{R}^{(1)}_{1m}(s)$ and $\widehat{R}^{(1)}_{2m}(s)$ satisfy
	$$
	\max _{0 \leq m \leq M_t-1} \sup _{s \in[0,\Delta t]}\Big\{\|\widehat{R}^{(1)}_{1m}(s)\|_h,~\|\widehat{R}^{(1)}_{2m}(s)\|_h \Big\} \leq \widehat{C}_1\left((\Delta t)^2+h^2\right),$$
	with $\widehat{C}_1$ depending on $u_e,~v_e$ and $\mathcal{S}$. 
	
	\vspace{2mm}
	\noindent\textbf{Step 2: Error estimate and $L^\infty$ boundedness}
	\vspace{2mm}
	
	Let $\widehat{\textbf{e}}_i(s):={\textbf{W}}_i(s)-\widehat{\textbf{W}}_i(s)$ for $i=1,2$. 
	\noindent Subtracting (\ref{eq4.5}) from (\ref{eq4.7}) yields
	\begin{equation}\label{eq4.10}
		\begin{cases} 
			\begin{aligned}
				\dfrac{d\widehat{\textbf{e}}_1(s)}{ds} + L_{1\kappa}\widehat{\textbf{e}}_1(s) = 
				N_{1\kappa}[\textbf{U}^m,\textbf{V}^m] -N_{1\kappa}[\widehat{\textbf{U}}(t_m),\widehat{\textbf{V}}(t_m)]- \widehat{R}_{1m}^{(1)}(s),
			\end{aligned} \\[1ex]
			\widehat{\textbf{e}}_1(0) = \textbf{U}^m -\widehat{ \textbf{U}}(t_m) =: \widehat{\textbf{e}}_1^m.
		\end{cases}
	\end{equation}
	Defining $ \widehat{\textbf{e}}_i^{m+1}:= \widehat{\textbf{e}}_i(\Delta t),~\widehat{\textbf{e}}_i^m:=\widehat{\textbf{e}}_i(0)$ for $i=1,2$, and solving (\ref{eq4.10}) over $[0,\Delta t]$, we have
	\begin{equation}\label{eq4.12} \begin{aligned}
			\widehat{\textbf{e}}_1^{m+1}=&\phi_{-1}(\Delta t L_{1\kappa})\widehat{\textbf{e}}_1^m+\Delta t \phi_0(\Delta t L_{1\kappa})\Big\{N_{1\kappa}[\textbf{U}^m,\textbf{V}^m] -N_{1\kappa}[\widehat{\textbf{U}}(t_m),\widehat{\textbf{V}}(t_m)]\Big\}\\
			&-\int_0^{\Delta t}e^{-(\Delta t-s)L_{1\kappa}}\widehat{R}_{1m}^{(1)}(s)\ ds.
	\end{aligned}\end{equation}
	Applying $I+\Delta tL_{1\kappa}$ to (\ref{eq4.12}) and then taking the discrete inner product with $\widehat{\textbf{e}}_1^{m+1}$ leads to
	\begin{equation}\label{eq4.13} \begin{aligned}
			LHS=\|\widehat{\textbf{e}}_1^{m+1}\|^2_h+\frac{\epsilon_u^2}{\tau_u}\Delta t\|M^{-1}A\widehat{\textbf{e}}_1^{m+1}\|^2_h+\kappa_1\Delta t(M^{-1}A\widehat{\textbf{e}}_1^{m+1},\widehat{\textbf{e}}_1^{m+1})_h,
	\end{aligned}\end{equation}
	and
	\begin{align*}
		RHS=&\Big( (I+\Delta tL_{1\kappa})\phi_{-1}(\Delta t L_{1\kappa})\widehat{\textbf{e}}_1^m,\widehat{\textbf{e}}_1^{m+1}\Big)_h\\
		&+\Delta t \Big( (I+\Delta tL_{1\kappa})\phi_{0}(\Delta t L_{1\kappa})\Big\{N_{1\kappa}[\textbf{U}^m,\textbf{V}^m] -N_{1\kappa}[\widehat{\textbf{U}}(t_m),\widehat{\textbf{V}}(t_m)]\Big\},\widehat{\textbf{e}}_1^{m+1}\Big)_h\\&-\Big( (I+\Delta tL_{1\kappa})\int_0^{\Delta t}e^{-(\Delta t-s)L_{1\kappa}}\widehat{R}^{(1)}_{1m}(s)\ ds,\widehat{\textbf{e}}_1^{m+1}\Big)_h\\
		=&: I_1+I_2+I_3.
	\end{align*}
	For \(I_1,\,I_3\), by Lemma \ref{le3} and Young's inequality, we have
	\begin{align} \label{T2I2}
		I_1{}&\leq\|\widehat{\textbf{e}}_1^m\|_h\ \|\widehat{\textbf{e}}_1^{m+1}\|_h\leq\ \dfrac{1}{2}\|\widehat{\textbf{e}}_1^m\|_h^2\ +\ \dfrac{1}{2}\|\widehat{\textbf{e}}_1^{m+1}\|_h^2,\nonumber \\
        I_3{}
    &=-\int_0^{\Delta t}
    \Big(
    \widehat{R}_{1m}^{(1)}(s),
    e^{-(\Delta t-s)L_{1\kappa}}
    (I+\Delta tL_{1\kappa})
    \widehat{\textbf{e}}_1^{m+1}
    \Big)_h\,ds
    \notag\\
    &\leq
    \frac{1}{2}\int_0^{\Delta t}
    \|\widehat{R}_{1m}^{(1)}(s)\|_h^2\,ds+
    \frac{1}{2}\int_0^{\Delta t}
    \|e^{-(\Delta t-s)L_{1\kappa}}
    (I+\Delta tL_{1\kappa})
    \widehat{\textbf{e}}_1^{m+1}\|_h^2\,ds
    \notag\\
    &\leq
    \frac{\Delta t}{2}
    \sup_{s\in[0,\Delta t]}
    \|\widehat{R}_{1m}^{(1)}(s)\|_h^2+
    \frac{1}{2}
    \Big(
    (I+\Delta tL_{1\kappa})^2
    \int_0^{\Delta t}
    e^{-2(\Delta t-s)L_{1\kappa}}\,ds
    \,\widehat{\textbf{e}}_1^{m+1},
    \widehat{\textbf{e}}_1^{m+1}
    \Big)_h\\
    &\leq
    \frac{\Delta t}{2}
    \sup_{s\in[0,\Delta t]}
    \|\widehat{R}_{1m}^{(1)}(s)\|_h^2+
    \frac{\Delta t}{2}
    \Big(
    (I+\Delta tL_{1\kappa})\widehat{\textbf{e}}_1^{m+1},
    \widehat{\textbf{e}}_1^{m+1}
    \Big)_h
    \notag\\
    &=
    \frac{\Delta t}{2}
    \sup_{s\in[0,\Delta t]}
    \|\widehat{R}_{1m}^{(1)}(s)\|_h^2
    +\frac{\Delta t}{2}
    \|\widehat{\textbf{e}}_1^{m+1}\|_h^2+
    \frac{(\Delta t)^2}{2}
    (L_{1\kappa}\widehat{\textbf{e}}_1^{m+1},
    \widehat{\textbf{e}}_1^{m+1})_h.\notag	
	\end{align}
	Since $\textbf{U}_{\Delta t}(t_m+s),~\textbf{V}_{\Delta t}(t_m+s)$ depend only on $u_e,~v_e$, we have
	\begin{equation}\label{*}
		\|\widehat{\textbf{U}}(t_m+s)-\textbf{U}_e(t_m+s)\|_{\infty} \leq C_2 \Delta t,\quad\|\widehat{\textbf{V}}(t_m+s)-\textbf{V}_e(t_m+s)\|_{\infty} \leq C_3 \Delta t,
	\end{equation}
	where $C_2$ and $C_3$ depend only on $u_e$, $v_e$, and $T$.
	When $\Delta t$ is sufficiently small, we derive
	\begin{align}
		\label{eq4.18}
		\|\widehat{\textbf{U}}(t_m+s)\|_{\infty} \leq\left\|\textbf{U}_e(t_m+s)\right\|_{\infty}+\frac{1}{2}\leq B,\\
		\|\widehat{\textbf{V}}(t_m+s)\|_{\infty} \leq\left\|\textbf{V}_e(t_m+s)\right\|_{\infty}+\frac{1}{2}\leq B.
	\end{align}
	For \(I_2\), we have
	\begin{equation}\label{**}
		\begin{aligned}
			I_2 = \ & \dfrac{\Delta t}{\tau_u}\Big( (I+\Delta tL_{1\kappa})\phi_{0}(\Delta t L_{1\kappa})M^{-1}A\Big\{f_1[\widehat{\textbf{U}}(t_m),\widehat{\textbf{V}}(t_m)]-f_1[\textbf{U}^m,\textbf{V}^m]\Big\},\widehat{\textbf{e}}_1^{m+1}\Big)_h \\
			&+ \Delta t\Big( (I+\Delta tL_{1\kappa})\phi_{0}(\Delta t L_{1\kappa})\Big\{ \kappa_1M^{-1}A\textbf{U}^m-\kappa_1 M^{-1}A\widehat{\textbf{U}}(t_m)\Big\},\widehat{\textbf{e}}_1^{m+1}\Big)_h\\
			\leq\ & \dfrac{\sqrt{2}\Delta t}{\tau_u} \|f_1[\textbf{U}^m,\textbf{V}^m]-f_1[\widehat{\textbf{U}}(t_m),\widehat{\textbf{V}}(t_m)]\|_h\ \|M^{-1}A\widehat{\textbf{e}}_1^{m+1}\|_h \\
			&+\sqrt{2}\kappa_1 \Delta  t\|\textbf{U}^m-\widehat{\textbf{U}}(t_m)\|_h\ \|M^{-1}A\widehat{\textbf{e}}_1^{m+1}\|_h \\
			\leq\ &\dfrac{\sqrt{2}\Delta t}{\tau_u} \Big\{\ (3B^2-1)\ \|\widehat{\textbf{e}}_1^m\|_h +\bigl(|\alpha|+2|\beta|
			B\bigr)\ \|\widehat{\textbf{e}}_2^m\|_h\Big\}\ \|M^{-1}A\widehat{\textbf{e}}_1^{m+1}\|_h \\
			&+\sqrt{2}\kappa_1 \Delta t\|\widehat{\textbf{e}}_1^{m}\|_h\  \|M^{-1}A\widehat{\textbf{e}}_1^{m+1}\|_h, 
	\end{aligned}\end{equation}
	by the fact 
	\begin{align*}
		\|f_1[\widehat{\textbf{U}}(t_m),\widehat{\textbf{V}}(t_m)]-f_1[\textbf{U}^m,\textbf{V}^m]\|_h\leq &\|f_1[\widehat{\textbf{U}}(t_m),\widehat{\textbf{V}}(t_m)]-f_1[\widehat{\textbf{U}}(t_m),\textbf{V}^m]\|_h \\&+\|f_1[\widehat{\textbf{U}}(t_m),\textbf{V}^m]-f_1[\textbf{U}^m,\textbf{V}^m]\|_h\\
		\leq &\ \bigl(|\alpha|+2|\beta|
		B\bigr)\ \|\widehat{\textbf{e}}_2^m\|_h+(3B^2-1)\ \|\widehat{\textbf{e}}_1^m\|_h.
	\end{align*}
	Then we derive
		\begin{align}\label{eq1}
			RHS \leq &\dfrac{1}{2}\|\widehat{\textbf{e}}_1^m\|_h^2\ +\ \dfrac{1}{2}\|\widehat{\textbf{e}}_1^{m+1}\|_h^2+\dfrac{\Delta t}{2} \underset{s\in[0,\Delta t]}{\sup}\|\widehat{R}^{(1)}_{1m}(s)\|^2_h\ +\dfrac{\Delta t}{2}\|\widehat{\textbf{e}}_1^{m+1}\|_h^2+
              \frac{(\Delta t)^2}{2}(L_{1\kappa}\widehat{\textbf{e}}_1^{m+1}, \widehat{\textbf{e}}_1^{m+1})_h \nonumber \\
			&+\dfrac{\sqrt{2}\Delta t }{\tau_u}\Big\{  (3B^2-1)\ \|\widehat{\textbf{e}}_1^m\|_h +\bigl(|\alpha|+2|\beta|
			B\bigr)\ \|\widehat{\textbf{e}}_2^m\|_h\ +\kappa_1 \tau_u\|\widehat{\textbf{e}}_1^{m}\|_h\Big\}\ \|M^{-1}A\widehat{\textbf{e}}_1^{m+1}\|_h\  \nonumber\\
			\leq & \dfrac{1}{2}\|\widehat{\textbf{e}}_1^m\|_h^2\ +\ \dfrac{1}{2}\|\widehat{\textbf{e}}_1^{m+1}\|_h^2+\dfrac{\Delta t}{2} \underset{s\in[0,\Delta t]}{\sup}\|\widehat{R}^{(1)}_{1m}(s)\|^2_h\ +\dfrac{\Delta t}{2}\|\widehat{\textbf{e}}_1^{m+1}\|_h^2\\
			&+\dfrac{3(3B^2-1)^2}{\tau_u\epsilon_u^2}\Delta t \|\widehat{\textbf{e}}_1^{m}\|_h^2+ \dfrac{3\kappa_1^2\tau_u}{\epsilon_u^2}\Delta t \|\widehat{\textbf{e}}_1^{m}\|_h^2+\dfrac{3\bigl(|\alpha|+2|\beta| B\bigr)^2}{\tau_u\epsilon_u^2}\Delta t \|\widehat{\textbf{e}}_2^{m}\|_h^2  \nonumber \\
			&+\dfrac{\epsilon_u^2}{2\tau_u}\Delta t(1+\Delta t) \|M^{-1}A\widehat{\textbf{e}}_1^{m+1}\|_h^2+\dfrac{\kappa_1(\Delta t)^2}{2}(M^{-1}A\widehat{\textbf{e}}_1^{m+1},\widehat{\textbf{e}}_1^{m+1})_h, \nonumber
	\end{align}
where we use $
    (L_{1\kappa}\widehat{\textbf{e}}_1^{m+1},
    \widehat{\textbf{e}}_1^{m+1})_h=\frac{\epsilon_u^2}{\tau_u}\|M^{-1}A\widehat{\textbf{e}}_1^{m+1}\|^2_h+{\kappa_1}(M^{-1}A\widehat{\textbf{e}}_1^{m+1},\widehat{\textbf{e}}_1^{m+1})_h.$
	Combining (\ref{eq1}) with (\ref{eq4.13}), noting that $\Delta t\leq \dfrac{1}{2}$, and setting
	$$K_1:=\dfrac{3(3B^2-1)^2}{\tau_u\epsilon_u^2}+\dfrac{3\kappa_1^2\tau_u}{\epsilon_u^2},\ K_2:=\dfrac{3\bigl(|\alpha|+2|\beta| B\bigr)^2}{\tau_u\epsilon_u^2},$$
	we have
	\begin{equation}\label{eq4.14}\begin{aligned}
			\frac{1}{2}\|\widehat{\textbf{e}}_1^{m+1}\|^2_h-\frac{1}{2}\|\widehat{\textbf{e}}_1^{m}\|^2_h\leq &\dfrac{\Delta t}{2}\|\widehat{\textbf{e}}_1^{m+1}\|^2_h+K_1\Delta t\|\widehat{\textbf{e}}_1^{m}\|^2_h+K_2\Delta t \|\widehat{\textbf{e}}_2^{m}\|_h^2\\&+\dfrac{\Delta t}{2}\underset{s\in[0,\Delta t]}{\sup}\|\widehat{R}_{1m}^{(1)}(s)\|_h^2,
	\end{aligned}\end{equation}
	where the positive semi-definiteness of $M^{-1}A$ is used so that the last term in (\ref{eq4.13}) is nonnegative.
	Summing (\ref{eq4.14}) from 0 to $m$ with $\widehat{\textbf{e}}^0_1=\widehat{\textbf{e}}^0_2=\textbf{0}$, and recalling that $\Delta t\leq \dfrac{1}{2}$, we derive
	\begin{equation}\label{eq4.16}
		\|\widehat{\textbf{e}}_1^{m+1}\|^2_h\leq (2+4K_1)\Delta t \sum_{k=1}^{m}\|\widehat{\textbf{e}}_1^{k}\|^2_h+4K_2\Delta t \sum_{k=1}^{m}\|\widehat{\textbf{e}}_2^{k}\|^2_h +2\Delta t\sum_{k=0}^{m} \underset{s\in[0,\Delta t]}{\sup}\|\widehat{R}_{1k}^{(1)}(s)\|_h^2.
	\end{equation}
	
	Subtracting (\ref{eq4.6}) from (\ref{eq4.8}) yields
	\begin{equation}\label{eq4.11}
		\begin{cases} 
			\begin{aligned}
				\dfrac{d\widehat{\textbf{e}}_2(s)}{ds} + L_{2\kappa}\widehat{\textbf{e}}_2(s) = 
				N_{2\kappa}[\textbf{U}^m,\textbf{V}^m] -N_{2\kappa}[\widehat{\textbf{U}}(t_m),\widehat{\textbf{V}}(t_m)]- \widehat{R}_{2m}^{(1)}(s),
			\end{aligned} \\[1ex]
			\widehat{\textbf{e}}_2(0) = \textbf{V}^m - \widehat{\textbf{V}}(t_m) ,
		\end{cases}
	\end{equation}
	and similarly, we can obtain the estimate of $\widehat{\textbf{e}}_2^{m+1}$ as
	\begin{equation}\label{eq4.17}
		\|\widehat{\textbf{e}}_2^{m+1}\|^2_h\leq 4G_1\Delta t \sum_{k=1}^{m}\|\widehat{\textbf{e}}_1^{k}\|^2_h+(2+4G_2)\Delta t \sum_{k=1}^{m}\|\widehat{\textbf{e}}_2^{k}\|^2_h+4\Delta t\sum_{k=0}^{m} \underset{s\in[0,\Delta t]}{\sup}\|\widehat{R}_{2k}^{(1)}(s)\|_h^2,
	\end{equation}
	where
	$$G_1:=\dfrac{3\bigl(|\alpha|+2|\beta| B\bigr)^2}{\tau_v\epsilon_v^2},\quad G_2:=\dfrac{3(3B^2-1+2|\beta| B)^2}{\tau_v\epsilon_v^2}+\dfrac{3\kappa_2^2\tau_v}{\epsilon_v^2}+\dfrac{8\sigma^2}{\tau_v^2}.$$
	Adding (\ref{eq4.16}) and (\ref{eq4.17}) gives 
	\begin{equation*}
		\begin{aligned}
			\|\widehat{\textbf{e}}_1^{m+1}\|^2_h+\|\widehat{\textbf{e}}_2^{m+1}\|^2_h\leq& 
			(2+4K_1+4G_1)\Delta t \sum_{k=1}^{m}\|\widehat{\textbf{e}}_1^{k}\|^2_h+(2+4K_2+4G_2)\Delta t \sum_{k=1}^{m}\|\widehat{\textbf{e}}_2^{k}\|^2_h\\
			&+2\Delta t\sum_{k=0}^{m} \underset{s\in[0,\Delta t]}{\sup}\|\widehat{R}_{1k}^{(1)}(s)\|_h^2+4\Delta t\sum_{k=0}^{m} \underset{s\in[0,\Delta t]}{\sup}\|\widehat{R}_{2k}^{(1)}(s)\|_h^2.\\
		\end{aligned}
	\end{equation*}
	Then, we have
	\begin{equation*}
		\begin{aligned}
			\|\widehat{\textbf{e}}_1^{m+1}\|^2_h+\|\widehat{\textbf{e}}_2^{m+1}\|^2_h\leq C_4 \Delta t\sum_{k=1}^{m}\Big\{\|\widehat{\textbf{e}}_1^{k}\|^2_h+\|\widehat{\textbf{e}}_2^{k}\|^2_h\Big\}+6\widehat{C}_1^2T\left((\Delta t)^2+h^2\right)^2,
		\end{aligned}
	\end{equation*}
	where \(C_4=\max\{2+4K_1+4G_1,\,2+4K_2+4G_2\}.\)
	Using the discrete Gronwall's inequality yields
	\begin{equation*}
		\|\widehat{\textbf{e}}_1^{m+1}\|^2_h+\|\widehat{\textbf{e}}_2^{m+1}\|^2_h\leq 6\widehat{C}_1^2Te^{C_4T}\left((\Delta t)^2+h^2\right)^2,
	\end{equation*}
	where \(\widehat{C}_1,~C_4\) are independent of \(\Delta t\) and \(h\).\ It is straightforward to obtain
	$$
	\|\textbf{U}^{m+1}-\widehat{\textbf{U}}\left(t_{m+1}\right)\|_h \leq \widehat{C} \left((\Delta t)^2+h^2\right),\quad\|\textbf{V}^{m+1}-\widehat{\textbf{V}}\left(t_{m+1}\right)\|_h \leq \widehat{C} \left((\Delta t)^2+h^2\right),
	$$
	where $\widehat{C}=\sqrt{ 6\widehat{C}_1^2Te^{C_4T}}$. Therefore, by (\ref{*}), we obtain
	\begin{equation}\label{eq2}
		\|\textbf{U}^{m+1}-\textbf{U}_e\left(t_{m+1}\right)\| _h\leq C_5(\Delta t+h^2),\quad
		\|\textbf{V}^{m+1}-\textbf{V}_e\left(t_{m+1}\right)\| _h\leq C_5(\Delta t+h^2),
	\end{equation}
	where $C_5=\widehat{C}+|\Omega|^{1/2}\max\{C_2,C_3\}$. Using the discrete inverse inequality, we have
	\begin{align*}
		\|\textbf{U}^{m+1}-\widehat{\textbf{U}}\left(t_{m+1}\right)\|_{\infty} &\leq \frac{C_{\mathrm{inv}}}{h}\|\textbf{U}^{m+1}-\widehat{\textbf{U}}\left(t_{m+1}\right)\|_h\leq C_{\mathrm{inv}} \widehat{C}\left(\frac{(\Delta t)^2}{h}+h\right).
	\end{align*}
	If $\Delta t \leq C^{\prime} h$ and $h \leq[2 C_{\mathrm{inv}} \widehat{C}(C^{\prime 2}+1)]^{-1}$, we obtain
	$$
	\|\textbf{U}^{m+1}-\widehat{\textbf{U}}\left(t_{m+1}\right)\|_{\infty} \leq \frac{1}{2}.
	$$
	Then, using (\ref{eq4.18}) yields
	\begin{align*}
		\|u_h^{m+1}\|_{L^\infty}=\|\textbf{U}^{m+1}\|_{\infty} &\leq\|\textbf{U}^{m+1}-\widehat{\textbf{U}}\left(t_{m+1}\right)\|_{\infty}+\|\widehat{\textbf{U}}\left(t_{m+1}\right)\|_{\infty}\\
		&\leq \frac{1}{2}+\|\textbf{U}_e(t_{m+1})\|_{\infty}+\frac{1}{2}\leq 1+\| u_e(t_{m+1})\|_{L^\infty}\leq B.
	\end{align*}
	Similarly, we establish
	\begin{align*}
		\|v_h^{m+1}\|_{L^\infty}=\|\textbf{V}^{m+1}\|_{\infty} &\leq B,
	\end{align*}
	which completes the proof.
\end{proof}
\begin{remark}
Without employing higher-order consistency analysis,
i.e., if the inverse inequality is directly applied to (\ref{eq2}), a quadratic
refinement path constraint $\Delta t\leq C'h^2$
is sufficient to ensure the boundedness of the
numerical solutions for any fixed $C'>0$.
The higher-order consistency analysis allows
this constraint to be relaxed to a linear
refinement path constraint $\Delta t\leq C'h$.
\end{remark}

\begin{remark}
	For the 3D case, the theoretical analysis differs primarily in the application of the inverse inequality. While the temporal step constraint remains $\Delta t \leq C^{\prime} h$, the spatial step size should satisfy $h \leq[2 C_{\mathrm{inv}} \widehat{C}(C^{\prime 2}+1)]^{-2}$.
\end{remark}

\subsubsection{Analysis of the second-order scheme}
Based on the theoretical analysis of the ETD1 scheme, we now present the convergence analysis and the uniform $L^\infty$ boundedness of numerical solutions for the ETDRK2 scheme.
\begin{theorem}\label{t3}\textup{(Error estimate for ETDRK2)}
	Suppose that the exact solutions $u_e,v_e$ of the model are smooth enough and $\{u_h^m\}_{0\leq m\leq M_t}$, $\{v_h^m\}_{0
		\leq m\leq M_t}$ are solutions of the ETDRK2 scheme. If $\Delta t$ and $h$ are sufficiently small and under the linear refinement path constraint $\Delta t\leq C''h$ with $C''>0$ any fixed constant, we have the error estimates and the uniform $L^\infty$ boundedness
	$$\|u_h^m-u_e(t_m)\|\leq C\left((\Delta t)^2+h^2\right),\quad\|u_h^m\|_{L^\infty}\leq B,\quad 0\leq m \leq M_t,$$
	$$\|v_h^m-v_e(t_m)\|\leq C\left((\Delta t)^2+h^2\right),\quad\|v_h^m\|_{L^\infty}\leq B,\quad 0\leq m \leq M_t,$$
	where the constant $C>0$ is independent of $\Delta t$ and $h$.
\end{theorem}
\begin{proof}
We still prove it by induction and make the assumption (\ref{bound}). 
	
	We rewrite the scheme (\ref{eq3.9})-(\ref{eq3.10}) as follows:
	\begin{equation}\label{eq4.19}
		\begin{cases} 
			\dfrac{d\textbf{W}_1(s)}{ds}+L_{1\kappa}\textbf{W}_1(s)={\Big(}1-\dfrac{s}{\Delta t}\Big)N_{1\kappa}[\textbf{U}^{m},\textbf{V}^m]+\dfrac{s}{\Delta t}N_{1\kappa}[\widetilde{\textbf{U}}^{m+1},\widetilde{\textbf{V}}^{m+1}], \\
			\textbf{W}_1(0)=\textbf{U}^m,
		\end{cases}
	\end{equation}
	and
	\begin{equation}\label{eq4.20}
		\begin{cases} 
			\dfrac{d\textbf{W}_2(s)}{ds}+L_{2\kappa}\textbf{W}_2(s)=\Big(1-\dfrac{s}{\Delta t}\Big)N_{2\kappa}[\textbf{U}^m,\textbf{V}^m]+\dfrac{s}{\Delta t}N_{2\kappa}[\widetilde{\textbf{U}}^{m+1},\widetilde{\textbf{V}}^{m+1}],\\
			\textbf{W}_2(0)=\textbf{V}^m,
		\end{cases}
	\end{equation}
	where \(\widetilde{\textbf{U}}^{m+1}\) and \(\widetilde{\textbf{V}}^{m+1}\) are given by the ETD1 scheme and $s\in[0,\Delta t]$.
	We define functions $\textbf{W}_{1e}(s)=\textbf{U}_e(t_m+s)$ and $\textbf{W}_{2e}(s)=\textbf{V}_e(t_m+s)$, which satisfy
	
	\begin{equation}\label{eq4.21}
		\begin{cases} 
			\begin{aligned}
				\dfrac{d\textbf{W}_{1e}(s)}{ds} + L_{1\kappa}\textbf{W}_{1e}(s) = 
				&\Big(1-\dfrac{s}{\Delta t}\Big)N_{1\kappa}[\textbf{U}_e(t_m),\textbf{V}_e(t_m)] \\
				&+ \dfrac{s}{\Delta t}N_{1\kappa}[\textbf{U}_e(t_{m+1}),\textbf{V}_e(t_{m+1})]+R_{1m}^{(2)}(s),
			\end{aligned} \\[1ex]
			\textbf{W}_{1e}(0)=\textbf{U}_{e}(t_m),
		\end{cases}
	\end{equation}
	\begin{equation}\label{eq4.22}
		\begin{cases} 
			\begin{aligned}
				\dfrac{d\textbf{W}_{2e}(s)}{ds} + L_{2\kappa}\textbf{W}_{2e}(s) = 
				&{\Big(}1-\dfrac{s}{\Delta t}{\Big)}N_{2\kappa}[\textbf{U}_e(t_m),\textbf{V}_e(t_m)] \\
				&+ \dfrac{s}{\Delta t}N_{2\kappa}[\textbf{U}_e(t_{m+1}),\textbf{V}_e(t_{m+1})]+R_{2m}^{(2)}(s),
			\end{aligned} \\[1ex]
			\textbf{W}_{2e}(0)=\textbf{V}_{e}(t_m),
		\end{cases}
	\end{equation}
	where $R_{1m}^{(2)}(s)$ and $R_{2m}^{(2)}(s)$ are truncated errors satisfying
	\[\underset{0\leq m\leq M_t-1}{\max}~\underset{s\in[0,\Delta t]}{\sup}\Big\{\|R_{1m}^{(2)}(s)\|_h,~ \|R_{2m}^{(2)}(s)\|_h\Big\}\leq C_6\left((\Delta t)^2+h^2\right),\]
	with $C_6$ depending on {$u_e,~v_e$ and $\mathcal{S}$.}
	
	Let $\textbf{e}_i(s):=\textbf{W}_i(s)-\textbf{W}_{ie}(s)$ for $i=1, 2$, and define $\textbf{e}_i^{m}:=\textbf{e}_i(0),~\textbf{e}_i^{m+1}:=\textbf{e}_i(\Delta t).$ 
	Subtracting (\ref{eq4.21}) from (\ref{eq4.19}), we have
	\begin{equation}\label{eq4.23}
		\begin{aligned}
			\textbf{e}_1^{m+1}=&\phi_{-1}(\Delta t L_{1\kappa})\textbf{e}_1^m+\Delta t (\phi_0-\phi_1)(\Delta t L_{1\kappa})\Big\{N_{1\kappa}[\textbf{U}^{m},\textbf{V}^m] \\ 
			&-N_{1\kappa}[\textbf{U}_e(t_m),\textbf{V}_e(t_m)]\Big\}
			+\Delta t \phi_1(\Delta t L_{1\kappa})\Big\{N_{1\kappa}[\widetilde{\textbf{U}}^{m+1},\widetilde{\textbf{V}}^{m+1}]\\
			&- N_{1\kappa}[\textbf{U}_e(t_{m+1}),\textbf{V}_e(t_{m+1})] \Big\}-\int_0^{\Delta t}e^{-(\Delta t-s)L_{1\kappa}}R_{1m}^{(2)}(s)\ ds.
	\end{aligned}\end{equation} 
	Applying $I+\Delta tL_{1\kappa}$ to (\ref{eq4.23}) and taking the discrete inner product with $\textbf{e}_1^{m+1}$ yield the following
	\begin{equation}\label{eq4.25}   \begin{aligned}
	\|\textbf{e}_1^{m+1}\|^2_h+\frac{\epsilon_u^2}{\tau_u}\Delta t\|M^{-1}A\textbf{e}_1^{m+1}\|^2_h+\kappa_1\Delta t(M^{-1}A\textbf{e}_1^{m+1},\textbf{e}_1^{m+1})_h=I_1+I_2+I_3+I_4,
	\end{aligned}\end{equation}
	where
	\begin{align*}
I_1:=&\Big( (I+\Delta tL_{1\kappa})\phi_{-1}(\Delta t L_{1\kappa})\textbf{e}_1^m,\textbf{e}_1^{m+1}\Big)_h,\\
I_2:=&\Delta t \Big((I+\Delta tL_{1\kappa})(\phi_0-\phi_1)(\Delta t L_{1\kappa})\Big\{\dfrac{1}{\tau_u}(-M^{-1}A)f_1[\textbf{U}^m,\textbf{V}^m]  +\kappa_1M^{-1}A\textbf{U}^m\\
&\quad \quad- \dfrac{1}{\tau_u}(-M^{-1}A)f_1[\textbf{U}_e(t_m),\textbf{V}_e(t_m)] -\kappa_1M^{-1}A\textbf{U}_e(t_m) \Big\},\textbf{e}_1^{m+1}
\Big)_h,\\
I_3:=&\Delta t \Big( (I+\Delta tL_{1\kappa})\phi_1(\Delta t L_{1\kappa})\Big\{\dfrac{1}{\tau_u}(-M^{-1}A)f_1[\widetilde{\textbf{U}}^{m+1},\widetilde{\textbf{V}}^{m+1}] +\kappa_1M^{-1}A\widetilde{\textbf{U}}^{m+1}\\
&\quad\quad- \dfrac{1}{\tau_u}(-M^{-1}A)f_1[\textbf{U}_e(t_{m+1}),\textbf{V}_e(t_{m+1})] -\kappa_1M^{-1}A\textbf{U}_e(t_{m+1}) \Big\},\textbf{e}_1^{m+1}\Big)_h,\\
I_4:=&-\Big( (I+\Delta tL_{1\kappa})\int_0^{\Delta t}e^{-(\Delta t-s)L_{1\kappa}}R^{(2)}_{1m}(s)\ ds,\textbf{e}_1^{m+1}\Big)_h.
\end{align*} 
For $I_1$ and $I_4$, we have
\begin{align*} 
I_1{}&\leq\ \dfrac{1}{2}\|\textbf{e}_1^m\|_h^2\ +\ \dfrac{1}{2}\|\textbf{e}_1^{m+1}\|_h^2,\\
I_4{}&\leq \dfrac{\Delta t}{2} \underset{s\in[0,\Delta t]}{\sup}\|R^{(2)}_{1m}(s)\|^2_h\ +\dfrac{\Delta t}{2}\|\textbf{e}_1^{m+1}\|_h^2+\frac{(\Delta t)^2}{2}(L_{1\kappa}\textbf{e}_1^{m+1},\textbf{e}_1^{m+1})_h.
\end{align*}
For \(I_2\) and \(I_3\), we denote \(\widetilde{\textbf{e}}_1^{m+1}:=\widetilde{\textbf{U}}^{m+1}-\textbf{U}_e(t_{m+1})\) and \(\widetilde{\textbf{e}}_2^{m+1}:=\widetilde{\textbf{V}}^{m+1}-\textbf{V}_e(t_{m+1})\). 
Since $\widetilde{\textbf{U}}^{m+1}$ and
$\widetilde{\textbf{V}}^{m+1}$ are given by the ETD1 scheme, we obtain from \eqref{bound} and Theorem~\ref{t2} that
$\|\widetilde{\textbf{U}}^{m+1}\|_\infty, \|\widetilde{\textbf{V}}^{m+1}\|_\infty\leq B$.
Thus, by Lemma \ref{le3}, following a derivation similar to that in (\ref{**}), we can obtain 
\begin{align*}
I_2 
\leq\ &\dfrac{\Delta t}{\tau_u} \Big\{(3B^2-1)\ \|\textbf{e}_1^m\|_h + \bigl(|\alpha|+2|\beta|
B\bigr)\ \|\textbf{e}_2^m\|_h\ \Big\}\ \|M^{-1}A\textbf{e}_1^{m+1}\|_h\\
&+\kappa_1\Delta  t \|\textbf{e}_1^{m}\|_h\  \|M^{-1}A\textbf{e}_1^{m+1}\|_h, \\
I_3
\leq\ & \dfrac{\Delta t}{\tau_u} \Big\{ (3B^2-1) \|\widetilde{\textbf{e}}_1^{m+1}\|_h+\bigl(|\alpha|+2|\beta| B\bigr)\ \|\widetilde{\textbf{e}}_2^{m+1}\|_h\Big\}\ \|M^{-1}A\textbf{e}_1^{m+1}\|_h\\
&+\kappa_1\Delta t\ \|\widetilde{\textbf{e}}_1^{m+1}\|_h\ \|M^{-1}A\textbf{e}_1^{m+1}\|_h.
\end{align*}
So, 
\begin{equation}\label{RHS}
\begin{aligned}
	\sum_{i=1}^{4}I_i\leq&  \ \dfrac{1}{2}\|\textbf{e}_1^m\|_h^2\ +\ \dfrac{1}{2}\|\textbf{e}_1^{m+1}\|_h^2+ \dfrac{\Delta t}{2} \underset{s\in[0,\Delta t]}{\sup}\|R^{(2)}_{1m}(s)\|^2_h\ +\dfrac{\Delta t}{2}\|\textbf{e}_1^{m+1}\|_h^2  \\
	&+K_1\Delta t \|\textbf{e}_1^{m}\|_h^2+K_2\Delta t \|\textbf{e}_2^{m}\|_h^2+K_1\Delta t \|\widetilde{\textbf{e}}_1^{m+1}\|_h^2+K_2\Delta t \|\widetilde{\textbf{e}}_2^{m+1}\|_h^2\\ 
	&+\frac{\epsilon_u^2}{2\tau_u}\Delta t(1+\Delta t) \|M^{-1}A\textbf{e}_1^{m+1}\|_h^2+\frac{\kappa_1(\Delta t)^2}{2}(M^{-1}A\textbf{e}_1^{m+1},\textbf{e}_1^{m+1})_h. 
	\end{aligned}\end{equation}

	From (\ref{eq4.13}) and (\ref{eq1}) in the proof of Theorem \ref{t2} , replacing (\ref{T2I2}) by $$I_3\leq(\Delta t)^2\underset{s\in[0,\Delta t]}{\sup}\!\|R^{(1)}_{1m}(s)\|_h^2+\dfrac{1}{4}\|\widetilde{\textbf{e}}_1^{m+1}\|^2_h+\frac{\Delta t}{4}(L_{1\kappa}\widetilde{\textbf{e}}_1^{m+1},\widetilde{\textbf{e}}_1^{m+1})_h,$$ we can obtain
	\begin{equation*}
\begin{aligned}
	\|\widetilde{\textbf{e}}_1^{m+1}\|_h^2 &+\dfrac{\epsilon_u^2}{\tau_u}\Delta t\|M^{-1}A\widetilde{\textbf{e}}_1^{m+1}\|_h^2 +\kappa_1\Delta t(M^{-1}A\widetilde{\textbf{e}}_1^{m+1},\widetilde{\textbf{e}}_1^{m+1})_h\\
	&\leq \  \dfrac{1}{2}\|\textbf{e}_1^m\|_h^2\ +\ \dfrac{3}{4}\|\widetilde{\textbf{e}}_1^{m+1}\|_h^2 +(\Delta t)^2 \underset{s\in[0,\Delta t]}{\sup}\|R^{(1)}_{1m}(s)\|^2_h+K_1\Delta t \|\textbf{e}_1^{m}\|_h^2+ K_2\Delta t \|\textbf{e}_2^{m}\|_h^2\\
	&\quad +\dfrac{3\epsilon_u^2}{4\tau_u}\Delta t \|M^{-1}A\widetilde{\textbf{e}}_1^{m+1}\|_h^2+\frac{\kappa_1\Delta t}{4}(M^{-1}A\widetilde{\textbf{e}}_1^{m+1},\widetilde{\textbf{e}}_1^{m+1})_h.
	\end{aligned}\end{equation*}
	Rearranging the above inequality yields
	\begin{equation}
\label{eqetd1a}
	\|\widetilde{\textbf{e}}_1^{m+1}\|_h^2 \leq (2+4K_1\Delta t) \|\textbf{e}_1^{m}\|_h^2+4K_2\Delta t  \|\textbf{e}_2^{m}\|_h^2+4(\Delta t)^2 \underset{s\in[0,\Delta t]}{\sup}\|R^{(1)}_{1m}(s)\|_h^2.
\end{equation}
	Similarly, 
	\begin{equation}\label{eqetd1b}
	\|\widetilde{\textbf{e}}_2^{m+1}\|_h^2 \leq \ (4+
	4G_2\Delta t)  \|\textbf{e}_2^{m}\|_h^2+4G_1\Delta t  \|\textbf{e}_1^{m}\|_h^2+4(\Delta t)^2 \underset{s\in[0,\Delta t]}{\sup}\|R^{(1)}_{2m}(s)\|_h^2.
	\end{equation}
	
	Combining (\ref{eq4.25}) with inequalities (\ref{RHS})-(\ref{eqetd1b}), we derive
	\begin{equation}\label{eq4.27}\begin{aligned}
	&\frac{1}{2}\|\textbf{e}_1^{m+1}\|^2_h-\frac{1}{2}\|\textbf{e}_1^{m}\|^2_h\\
	&\leq \dfrac{\Delta t}{2}\|\textbf{e}_1^{m+1}\|^2_h+K(1+\Delta t)\Delta t\|\textbf{e}_1^{m}\|^2_h+K(1+\Delta t)\Delta t \|\textbf{e}_2^{m}\|_h^2\\
	&\quad+K\Delta t\Big\{\underset{s\in[0,\Delta t]}\sup\!\!\|R_{1m}^{(2)}(s)\|_h^2+(\Delta t)^2\underset{s\in[0,\Delta t]}{\sup}\!\!\|R_{1m}^{(1)}(s)\|_h^2+(\Delta t)^2\underset{s\in[0,\Delta t]}{\sup}\!\!\|R_{2m}^{(1)}(s)\|_h^2\Big\},
	\end{aligned}\end{equation}
	where $K$ depends on the parameters in $\mathcal{S}$. 
	
Summing (\ref{eq4.27}) from 0 to $m$ with $\textbf{e}^0_1=\textbf{e}^0_2=\textbf{0}$, we obtain that, for $ \Delta t \leq \frac{1}{2}$ 
\begin{equation}\label{eq4.28}\begin{aligned}
\|\textbf{e}_1^{m+1}\|^2_h\leq & (2+6K)\Delta t \sum_{k=1}^{m}\|\textbf{e}_1^{k}\|^2_h+6K\Delta t \sum_{k=1}^{m}\|\textbf{e}_2^{k}\|^2_h+4K\Delta t\sum_{k=0}^{m}\Big\{\underset{s\in[0,\Delta t]}{\sup}\|R_{1k}^{(2)}(s)\|_h^2\\&+(\Delta t)^2\underset{s\in[0,\Delta t]}{\sup}\|R_{1k}^{(1)}(s)\|_h^2+(\Delta t)^2\underset{s\in[0,\Delta t]}{\sup}\|R_{2k}^{(1)}(s)\|_h^2\Big\}.
\end{aligned}\end{equation}

Applying the same procedure to (\ref{eq4.22}) and (\ref{eq4.20}) yields, for $\Delta t \leq \frac{1}{2}$,
\begin{equation}\label{eq4.29}\begin{aligned}
\|\textbf{e}_2^{m+1}\|^2_h\leq & ~6G\Delta t \sum_{k=1}^{m}\|\textbf{e}_1^{k}\|^2_h+(2
+6G)\Delta t \sum_{k=1}^{m}\|\textbf{e}_2^{k}\|^2_h
+4G\Delta t\sum_{k=0}^{m}\Big\{\underset{s\in[0,\Delta t]}{\sup}\|R_{2k}^{(2)}(s)\|_h^2\\&+(\Delta t)^2\underset{s\in[0,\Delta t]}{\sup}\|R_{1k}^{(1)}(s)\|_h^2+(\Delta t)^2\underset{s\in[0,\Delta t]}{\sup}\|R_{2k}^{(1)}(s)\|_h^2\Big\},
\end{aligned}\end{equation}
where $G$ depends on the parameters in $\mathcal{S}$.

By adding the inequalities (\ref{eq4.28}) and (\ref{eq4.29}), we obtain:
\begin{equation*}
\begin{aligned}
\|\textbf{e}_1^{m+1}\|^2_h+\|\textbf{e}_2^{m+1}\|^2_h\leq C_7 \Delta t\sum_{k=1}^{m}\Big\{\|\textbf{e}_1^{k}\|^2_h+\|\textbf{e}_2^{k}\|^2_h\Big\}+C_{8}T\left((\Delta t)^2+h^2\right)^2,
\end{aligned}
\end{equation*}
where
\(C_7=2+6K+6G,~C_8=8(K+G)C_1^2+4(K+G)C_6^2.\)
Using the discrete Gronwall's inequality, we have
\begin{equation*}
\|\textbf{e}_1^{m+1}\|^2_h+\|\textbf{e}_2^{m+1}\|^2_h\leq C_{8}Te^{C_7 T}\left((\Delta t)^2+h^2\right)^2.
\end{equation*}
It is straightforward to show that
\begin{equation*}
\|\textbf{U}^{m+1}-\textbf{U}_e(t_{m+1})\|_h
\leq C_{9}\left((\Delta t)^2+h^2\right),~ \|\textbf{V}^{m+1}-\textbf{V}_e(t_{m+1})\|_h
\leq C_{9}\left((\Delta t)^2+h^2\right),
\end{equation*}
where \(C_{9}=\sqrt{C_{8}Te^{C_7 T}}\). By using the discrete inverse inequality, 
\begin{align*}
\|\textbf{U}^{m+1}\|_{\infty} &\leq \|\textbf{U}^{m+1}-\textbf{U}_e(t_{m+1})\|_{\infty}+\|\textbf{U}_e(t_{m+1})\|_{\infty}\\
&\leq \dfrac{C_{inv}}{h}\|\textbf{e}_1^{m+1}\|_h+\|\textbf{U}_e(t_{m+1})\|_{\infty}{\leq  C_{9}C_{inv}\left(\frac{(\Delta t)^2}{h}+h\right)+\|u_e(t_{m+1})\|_{L^\infty}.}
\end{align*}
If $\Delta t \leq C''h$ and $h \leq [ C_{9}C_{inv}(C''^2+1)]^{-1}$, then we derive
\begin{align*}
\|u_h^{m+1}\|_{L^\infty}=\|\textbf{U}^{m+1}\|_{\infty} &\leq 1+\|u_e(t_{m+1})\|_{L^\infty}\leq B.
\end{align*}
Similarly, we can obtain {\(\|v_h^{m+1}\|_{L^\infty}\leq B\)}, which completes the proof.
\end{proof}
\begin{remark}
For the 3D case, the theoretical analysis differs primarily in the application of the inverse inequality. While the temporal step constraint remains $\Delta t \leq C'' h$, the spatial mesh size should satisfy $h \leq [ C_{9}C_{inv}(C''^2+1)]^{-2}$.
\end{remark}

\begin{remark}
The restrictions on $\Delta t$ and $h$ in Theorems~\ref{t2}
and \ref{t3} are sufficient rather than necessary conditions
for establishing the theoretical results. Due to the
estimates employed in the convergence analysis, these
restrictions may be rather conservative. In practical
computations, the proposed schemes exhibit good stability
and convergence properties under much less restrictive
conditions, as demonstrated by the numerical experiments
in Section \ref{sec5}.
\end{remark}

\subsection{Discrete energy dissipation law}
In this subsection, we prove that the proposed numerical schemes satisfy the energy dissipation law. The discrete energy is defined as
\[E_h(u_h,v_h)=\dfrac{\epsilon_u^2}{2}\|\nabla u_h\|^2+\dfrac{\epsilon_v^2}{2}\|\nabla v_h\|^2+\Big(W(u_h,v_h),1\Big)_h+\dfrac{\sigma}{2}\|v_h-\overline{v}_h\|^2_{-1,\,h}.\]
We also let $\|(-\Delta_h)^{-1}\|_{\infty}$
denote the optimal constant $C$ such that
$\|(-\Delta_h)^{-1}f\|_{L^\infty}
\leq C\|f\|_{L^\infty},$
$\forall f\in\mathring{V}_h^{\mathrm{per}}.$
Before presenting the theorem, we give the following lemma, whose proof is left in Appendix A.
\begin{lemma}\label{le8}
For any $u_1,u_2,v_1,v_2\in {V}_h^{\mathrm{per}} $ and $\overline{u}_1=\overline{u}_2,~\overline{v}_1=\overline{v}_2$, we have
\begin{equation*}
\begin{aligned}
E_h(u_2,v_2)-E_h(u_1,v_1)\leq &\Big(-\epsilon_u^2\Delta_h\mathbf{U}_2+\kappa_1\tau_u\mathbf{U}_2+ f_1[\mathbf{U}_1,\mathbf{V}_1]-\kappa_1\tau_u\mathbf{U}_1,\mathbf{U}_2-\mathbf{U}_1\Big)_h\\
&+\Big(-\epsilon_v^2\Delta_h\mathbf{V}_2+\kappa_2\tau_v\mathbf{V}_2
+ f_2[\mathbf{U}_1,\mathbf{V}_1]-\kappa_2\tau_v\mathbf{V}_1\\
&\quad\quad +\sigma(-\Delta_h)^{-1}(\mathbf{V}_1-\overline{\mathbf{V}}_1),\mathbf{V}_2-\mathbf{V}_1\Big)_h,
\end{aligned}
\end{equation*}
where $\mathbf{U}_1,~\mathbf{U}_2,~\mathbf{V}_1,~\mathbf{V}_2$
denote the vectors of nodal values of $u_1,~u_2,~v_1,~v_2$ on the grid points and $\|\mathbf{U}_1\|_\infty,~\|\mathbf{U}_2\|_\infty,~\|\mathbf{V}_1\|_\infty,~\|\mathbf{V}_2\|_\infty\leq B$
when
$$
\kappa_1\geq  \dfrac{3B^2-1}{2\tau_u}+\dfrac{|\alpha|+2|\beta| B}{2\tau_u}=:C_{10},$$
$$\kappa_2\geq \dfrac{3B^2-1+2|\beta| B}{2\tau_v}+\dfrac{|\alpha|+2|\beta| B}{2\tau_v}+\dfrac{\sigma\|(-\Delta_h)^{-1}\|_{\infty}}{2\tau_v}=:C_{11}.$$
\end{lemma}
Based on Lemma \ref{le8}, we can obtain the following theorem on the dissipation of discrete energy.
\begin{theorem}\label{t4}\textup{(Energy dissipation law)}
Under the conditions of Theorems \ref{t2} and \ref{t3} for
the ETD1 and ETDRK2 schemes, respectively,
if $\kappa_1\geq C_{10}$ and $\kappa_2\geq C_{11}$,
the numerical solutions satisfy
\[E_h(u_h^{m+1},v_h^{m+1})
\leq
E_h(u_h^{m},v_h^{m}).\]
\end{theorem}
\begin{proof}
We first consider the proof of the ETD1 scheme. By Theorem \ref{t2}, we have $\|u_h^m\|_{L^\infty}$, $\|u_h^{m+1}\|_{L^\infty}$, $\|v_h^m\|_{L^\infty},~\|v_h^{m+1}\|_{L^\infty}\leq B$.  
Using Lemma \ref{le8} and setting $E_h^{m}=E_h(u_h^{m},v_h^{m})$, we then obtain
\begin{align*}
E_h^{m+1}-{E}_h^{m} &\leq \Big(-\epsilon_u^2\Delta_h\textbf{U}^{m+1}+\kappa_1\tau_u\textbf{U}^{m+1}+ f_1[{\textbf{U}}^{m},{\textbf{V}}^{m}]-\kappa_1\tau_u{\textbf{U}}^{m},\textbf{U}^{m+1}-{\textbf{U}}^{m}\Big)_h\\
&\quad+\Big(-\epsilon_v^2\Delta_h\textbf{V}^{m+1}+\kappa_2\tau_v\textbf{V}^{m+1}+ f_2[{\textbf{U}}^{m},{\textbf{V}}^{m}]-\kappa_2\tau_v{\textbf{V}}^{m}\\
&\quad \quad\quad+\sigma(-\Delta_h)^{-1}({\textbf{V}}^{m}-\overline{{\textbf{V}}^{m}}),\textbf{V}^{m+1}-{\textbf{V}}^{m}\Big)_h,
\end{align*}
when $\kappa_1\geq  C_{10}$ and $\kappa_2\geq C_{11}.$
Following the method in Theorem 2.1 of \cite{fu2022energy}, the energy inequality can be easily derived.
By the same argument, the result for the ETDRK2 scheme is obtained and is therefore omitted.
\end{proof}
\begin{remark}
The analytical framework developed in this work is
expected to be applicable to homogeneous Neumann
boundary conditions. In this case, although the diagonal
entries of the lumped mass matrix are generally no longer
identical, the discrete Laplace operator remains
self-adjoint with respect to the lumped mass inner product.
\end{remark}

\section{Numerical experiments}\label{sec5}
In this section, we conduct numerical experiments for the DCH 
model to verify the accuracy and energy stability of the proposed 
ETD schemes, and present various two-dimensional morphologies 
of soft-confined copolymers. To improve the computational 
efficiency, the fast Fourier transform (FFT) is employed. 
In practice, the choice of the stabilizing parameters 
$\kappa_1$ and $\kappa_2$ can be guided by the expected bounds 
of the numerical solutions and the sufficient conditions for 
energy stability given in Theorem~\ref{t4}. Since these 
conditions are sufficient rather than necessary, smaller values 
may be used in practice, provided that discrete energy 
dissipation is verified numerically.
Here, we empirically choose the stabilizing parameters 
$\kappa_1=\kappa_2=10$. 
Throughout this section, the computational domain is set as 
$\Omega=[0,1]^2$, and the spatial mesh size is taken as 
$h=1/128$ unless otherwise specified.
\subsection{Convergence tests and phase transition behaviors}
\label{sec5.1}
We first examine the temporal and spatial convergence rates of the ETD1 and ETDRK2 schemes by using a numerical example with the following initial condition.
\begin{equation}\label{eq5.1}
	u_0=\sin(2x(x-1)y(y-1)),\ v_0 = \cos (10(x - y))x(x - 1)y(y -1).
\end{equation}
The model parameters are fixed as $\alpha=0.1$, $\beta=-1$, $\sigma=100$, $\tau_u=1$, $\tau_v=20$, and $\epsilon_u=\epsilon_v=0.1$.
To verify the temporal convergence order, we choose $h=1/128$ and take the numerical solutions computed with $\Delta t=10^{-5}/16$ at $T=0.02$ as the benchmark solutions for evaluating the errors corresponding to $\Delta t=10^{-4}/2^i$, $i=0,1,\ldots,4$. 
To verify the spatial convergence order, we set $\Delta t=0.001$ and take the numerical solutions obtained with $h=1/1024$ at $T=0.02$ as the benchmark solutions for evaluating the errors corresponding to $h=1/2^{i}$, $i=4,5,\ldots,8$. 
The results are displayed in Tables \ref{tab:ETD1_errors}-\ref{tab:ETDRK2_space_errors} and
clearly confirm that both schemes achieve the
expected convergence orders.
\begin{table}[!htb]
	\centering
	\caption{The discrete numerical errors and the corresponding temporal convergence rates generated by the ETD1 scheme.}
	\label{tab:ETD1_errors}
	\begin{cicptabular}{c cc ccc}
		\hline
		$\Delta t$   & $10^{-4}$ & $10^{-4}/2$ & $10^{-4}/4$ & $10^{-4}/8$ & $10^{-4}/16$ \\
		\hline
		$L^{\infty}$ error ($u_h$) & $1.729 \times 10^{-3}$ & $8.608 \times 10^{-4}$ & $4.254 \times 10^{-4}$ & $2.074 \times 10^{-4}$ & $9.825 \times 10^{-5}$ \\
		Rate      & --      & $1.0058$         & $1.0168$         & $1.0367$         & $1.0776$         \\
		\hline
		$L^2$ error ($u_h$) & $5.683 \times 10^{-4}$ & $2.842 \times 10^{-4}$ & $1.407 \times 10^{-4}$ & $6.868 \times 10^{-5}$ & $3.256 \times 10^{-5}$ \\
		Rate      & --      & $0.9998$         & $1.0137$         & $1.0352$         & $1.0768$         \\
		\hline
		$L^{\infty}$ error ($v_h$) &
		$1.614 \times 10^{-3}$ & $8.254 \times 10^{-4}$ & $4.133 \times 10^{-4}$ & $2.027 \times 10^{-4}$ & $9.636 \times 10^{-5}$\\
		Rate      & --      & $0.9677$       & $0.9981$       &    $1.0275$    & $1.0730$      \\   
		\hline
		$L^2$ error ($v_h$) &
		$7.800 \times 10^{-4}$ & $3.974 \times 10^{-4}$ & $1.986 \times 10^{-4}$ & $9.733 \times 10^{-5}$ & $4.624 \times 10^{-5}$\\
		Rate      & --      & $0.9729$       & $1.0008$       &    $1.0288$    & $1.0737$      \\   
		\hline
	\end{cicptabular}
\end{table}
\begin{table}[!htb]
	\centering
	\caption{The discrete numerical errors and the corresponding temporal convergence rates generated by the ETDRK2 scheme.}
	\label{tab:ETDRK2_errors}
	\begin{cicptabular}{c cc ccc}
		\hline
		$\Delta t$   & $10^{-4}$ & $10^{-4}/2$ & $10^{-4}/4$ & $10^{-4}/8$ & $10^{-4}/16$ \\
		\hline
		$L^{\infty}$ error ($u_h$) & $6.978 \times 10^{-5}$ & $1.813 \times 10^{-5}$ & $4.625 \times 10^{-6}$ & $1.166 \times 10^{-6}$ & $2.910 \times 10^{-7}$ \\
		Rate      & --      & $1.9443$         & $1.9710$         & $1.9874$         & $2.0031$         \\
		\hline
		$L^2$ error ($u_h$) & $1.974 \times 10^{-5}$ & $5.151 \times 10^{-6}$ & $1.318 \times 10^{-6}$ & $3.328 \times 10^{-7}$ & $8.309 \times 10^{-8}$ \\
		Rate      & --      & $1.9377$         & $1.9670$         & $1.9852$         & $2.0020$         \\
		\hline
		$L^{\infty}$ error ($v_h$) &
		$1.949 \times 10^{-4}$ & $5.320 \times 10^{-5}$ & $1.391 \times 10^{-5}$ & $3.551 \times 10^{-6}$ & $8.912 \times 10^{-7}$\\
		Rate      & --      & $1.8735$       & $1.9355$       &    $1.9697$    & $1.9944$      \\ 
		\hline
		$L^2$ error ($v_h$) &
		$1.032 \times 10^{-4}$ & $2.833 \times 10^{-5}$ & $7.434 \times 10^{-6}$ & $1.902 \times 10^{-6}$ & $4.780 \times 10^{-7}$\\
		Rate      & --      & $1.8651$       & $1.9300$       &    $1.9665$    & $1.9926$      \\ 
		\hline
	\end{cicptabular}
\end{table}
\begin{table}[!htb]
	\centering
	\caption{The discrete numerical errors and the corresponding spatial convergence rates generated by the ETD1 scheme.}
	\label{tab:ETD1_space_errors}
	\begin{cicptabular}{c cc ccc}
		\hline
		$h$   & $1/16$ & $1/32$ & $1/64$ & $1/128$ & $1/256$ \\
		\hline
		$L^{\infty}$ error ($u_h$) & $4.846\times10^{-3}$ & $1.167\times10^{-3}$ & $2.883\times10^{-4}$& $7.107\times10^{-5}$ & $1.691\times10^{-5}$ \\
		Rate      & --      & $2.0542$         & $2.0170$       & $2.0202$         & $2.0712$         \\
		\hline
		$L^{2}$ error ($u_h$) & $2.102\times10^{-3}$ & $5.259\times10^{-4}$ & $1.312\times10^{-4}$ & $3.241\times10^{-5}$ & $7.717\times10^{-6}$ \\
		Rate      & --      & $1.9991$         & $2.0034$       & $2.0168$         & $2.0703$         \\
		\hline
		$L^{\infty}$ error ($v_h$) &
		$1.388\times10^{-3}$ & $3.476\times10^{-4}$ & $8.667\times10^{-5}$ & $2.141\times10^{-5}$ & $5.099\times10^{-6}$\\
		Rate      & --      & $1.9975$       & $2.0037$       &    $2.0170$    & $2.0704$       \\ 
		\hline
		$L^2$ error ($v_h$) &
		$4.557\times10^{-4}$ & $1.249\times10^{-4}$ & $3.188\times10^{-5}$ & $7.921\times10^{-6}$ & $1.889\times10^{-6}$\\
		Rate      & --      & $1.8670$       & $1.9707$      &    $2.0087$    & $2.0683$      \\ 
	\hline
	\end{cicptabular}
\end{table}
\begin{table}[!htb]
	\centering
	\caption{The discrete numerical errors and the corresponding spatial convergence rates generated by the ETDRK2 scheme.}
	\label{tab:ETDRK2_space_errors}
	\begin{cicptabular}{c cc ccc}
		\hline
		$h$   & $1/16$ & $1/32$ & $1/64$ & $1/128$ & $1/256$ \\
	\hline
		$L^{\infty}$ error ($u_h$) & $6.829\times10^{-3}$ & $1.637\times10^{-3}$ & $4.038\times10^{-4}$& $9.951\times10^{-5}$ & $2.368\times10^{-5}$ \\
		Rate      & --      & $2.0610$         & $2.0190$       & $2.0208$        & $2.0713$         \\
	\hline
		$L^{2}$ error ($u_h$) & $2.537\times10^{-3}$ & $6.273\times10^{-4}$ & $1.560\times10^{-4}$ & $3.853\times10^{-5}$ & $9.171\times10^{-6}$ \\
		Rate      & --      & $2.0156$         & $2.0075$       & $2.0179$         & $2.0706$       \\
	\hline
		$L^{\infty}$ error ($v_h$) &
		$1.764\times10^{-3}$ & $4.363\times10^{-4}$ & $1.084\times10^{-4}$ & $2.677\times10^{-5}$ & $6.373\times10^{-6}$\\
		Rate      & --      & $2.0154$       & $2.0083$       &    $2.0181$    & $2.0707$       \\ 
	\hline
		$L^2$ error ($v_h$) &
		$5.384\times10^{-4}$ & $1.454\times10^{-4}$ & $3.694\times10^{-5}$ & $9.169\times10^{-6}$ & $2.186\times10^{-6}$\\
		Rate      & --      & $1.8893$       & $1.9764$      &    $2.0101$    & $2.0687$      \\ 
	\hline
	\end{cicptabular}
\end{table}

\begin{figure}[htbp]
	\centering
	
	\subfloat[Energy evolution for different $\Delta t$.]{
		\includegraphics[width=0.47\textwidth]{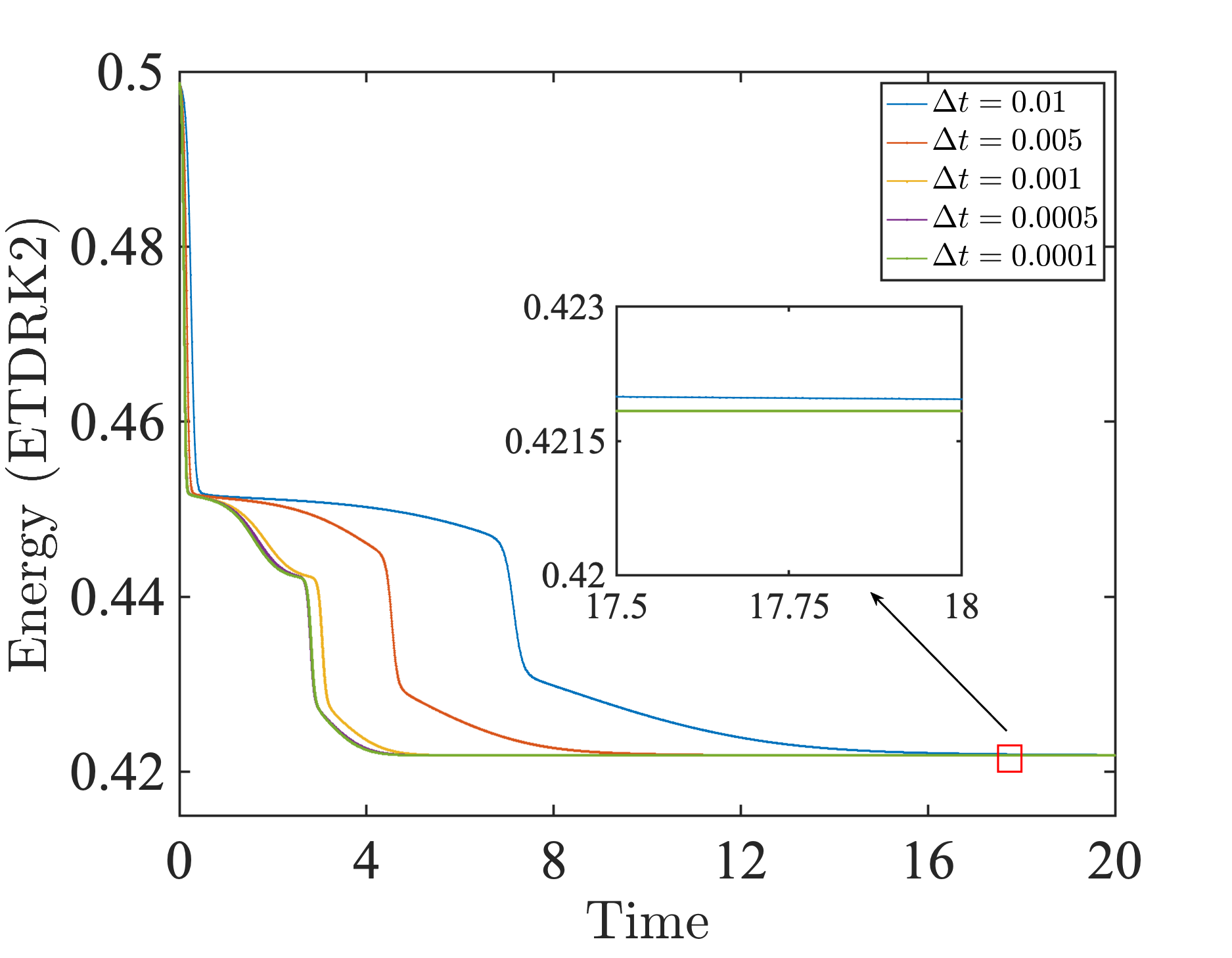}
		\label{fig:energy}
	}
	\hfill
	\subfloat[Mass evolution of $\overline{u}_h$ and $\overline{v}_h$.]{
		\includegraphics[width=0.47\textwidth]{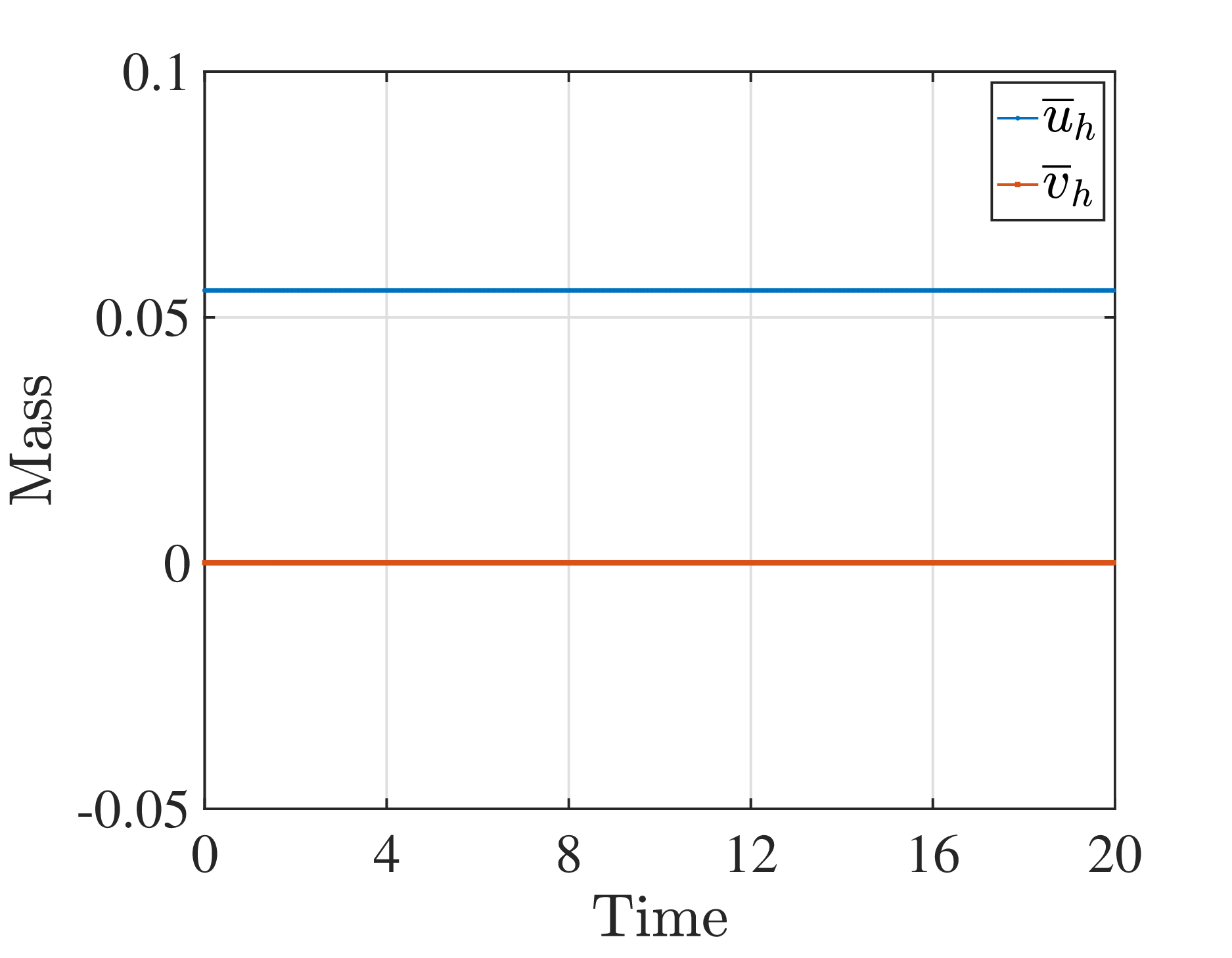}
		\label{fig:mass}
	}
	\caption{Energy and mass evolution.}\label{fig:energy_mass}
\end{figure}

\begin{figure}[!htb]
	\centering
	
	\includegraphics[width=0.44\textwidth]{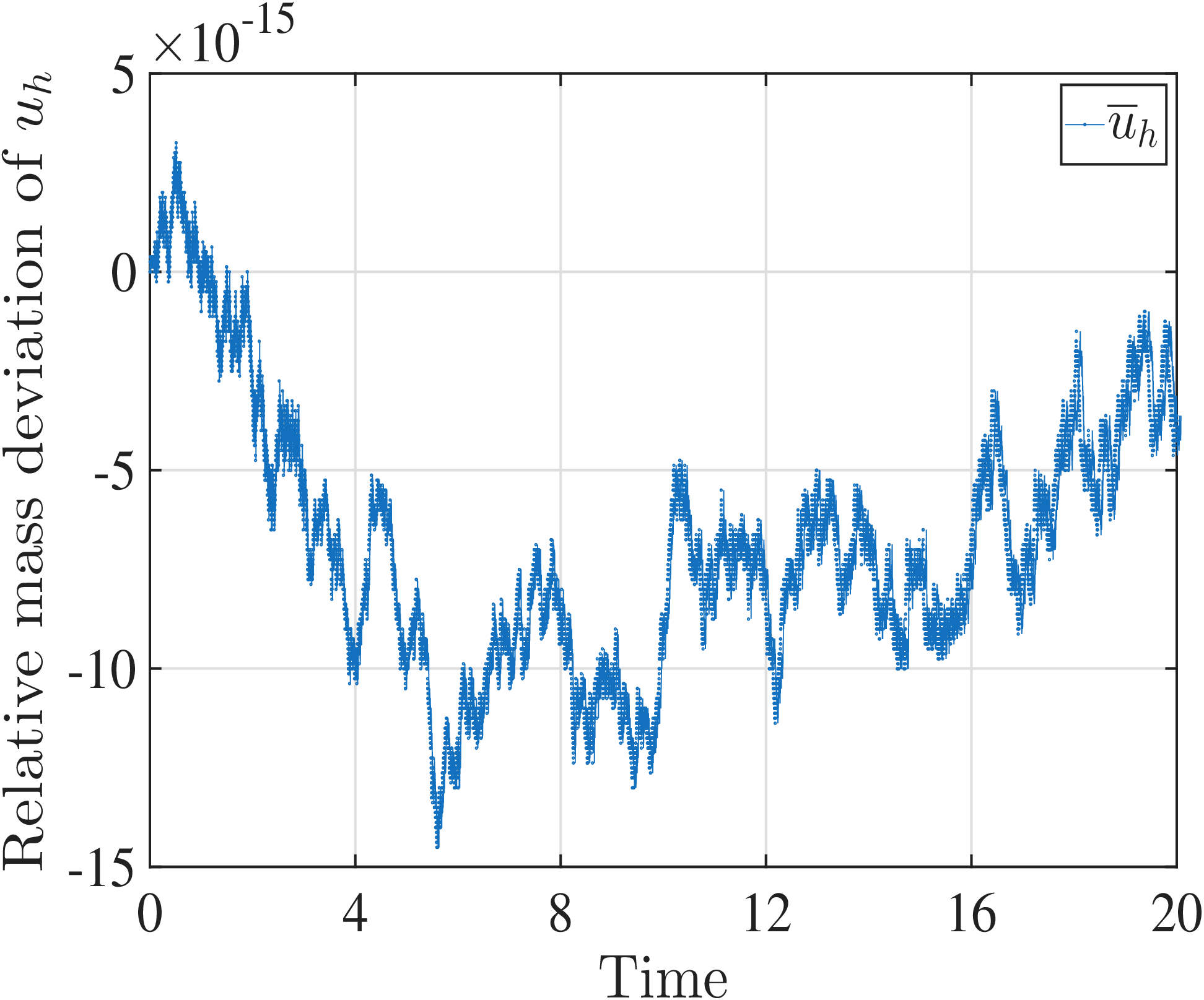}
	\hspace{0.07\textwidth}
	\includegraphics[width=0.44\textwidth]{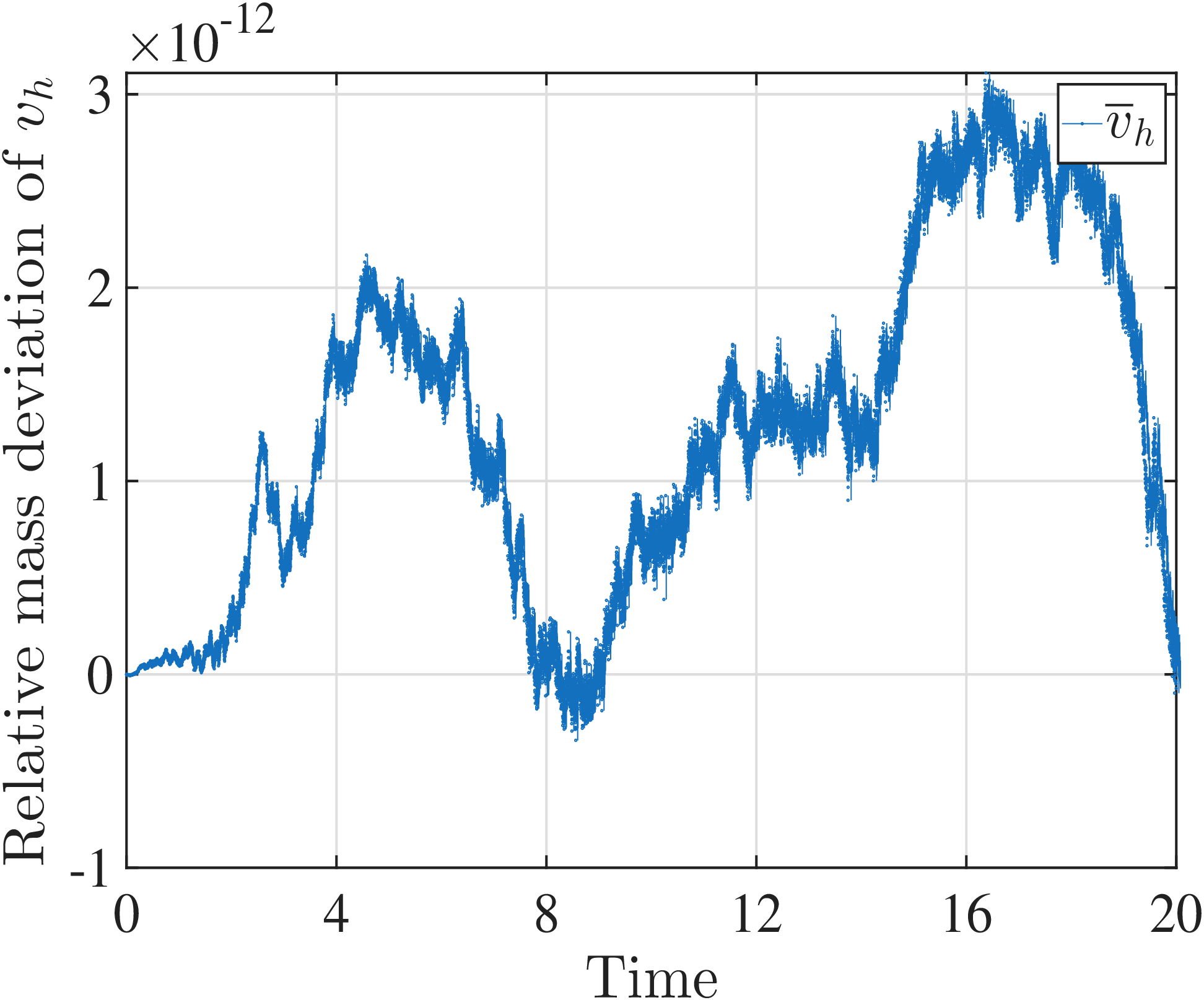}
	
	\caption{Evolution of the relative mass deviations of
		$u_h$ and $v_h$ over time.}
	\label{fig:mass_uv}
\end{figure}

\begin{figure}[htbp]
	\centering
	\vspace{-0.1cm}
	\includegraphics[width=0.98\textwidth]{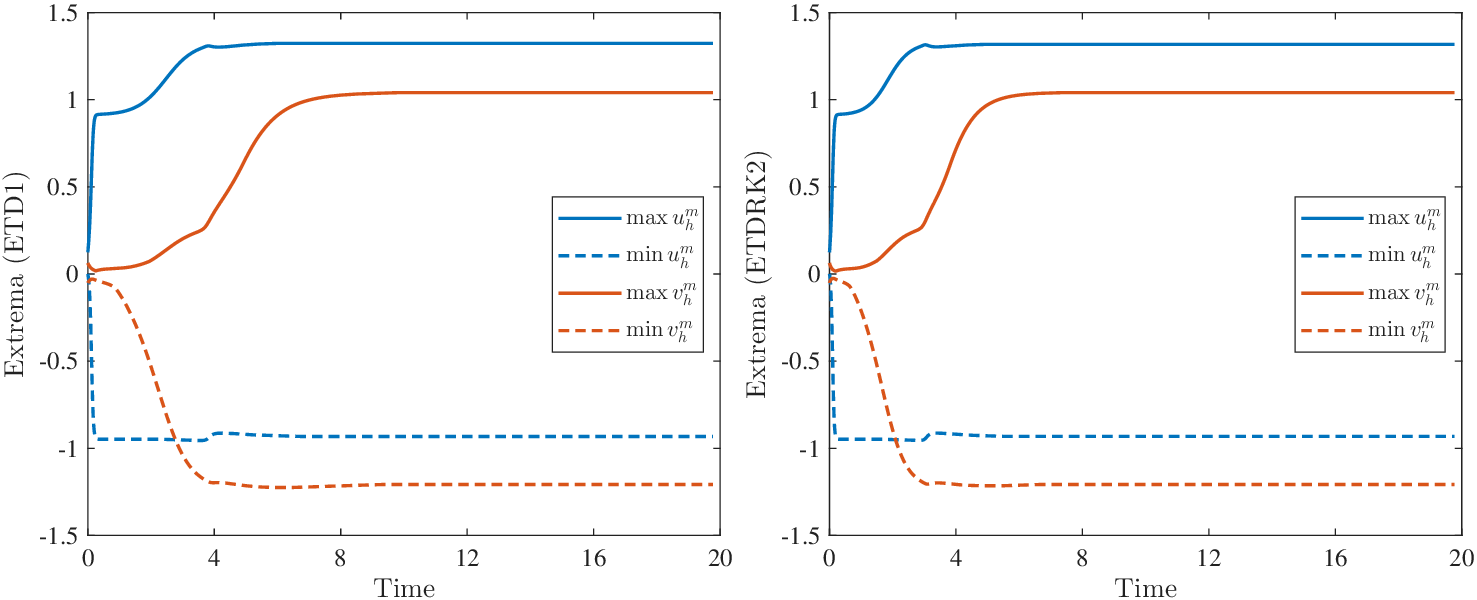}
	\caption{Time evolution of the maximum and minimum 
	values of $u_h$ and $v_h$ for $\Delta t=0.001$.}
	\label{fig:bound}
\end{figure}

In Fig. \ref{fig:energy_mass}(a), we plot the evolution curves of the discrete energy under the ETDRK2 scheme for various time steps. 
It can be observed that the scheme preserves the discrete
energy dissipation property for all the tested time step sizes. 
When $\Delta t = 0.001,~0.0005,~0.0001$, the curves almost overlap, and thus $\Delta t = 0.001$ is chosen for the subsequent simulations. 
With $\Delta t = 0.001$, Fig. \ref{fig:energy_mass}(b) illustrates the evolution of $\overline{u}_h$ and $\overline{v}_h$, while Fig. \ref{fig:mass_uv} shows the evolution of the relative
mass deviations from the initial masses, thereby
demonstrating the mass conservation property.
Furthermore, Fig.~\ref{fig:bound} shows the time evolution
of the maximum and minimum values of $u_h$ and $v_h$
obtained by the ETD1 and ETDRK2 schemes with $\Delta t=0.001$,
providing numerical evidence for the $L^\infty$ boundedness
of the numerical solutions.
It is worth noting that the constraint in Theorems \ref{t2} and \ref{t3} represents a theoretical requirement rather than a practical restriction.

\begin{figure}[!htb]
	\centering
	\includegraphics[width=0.99\textwidth]{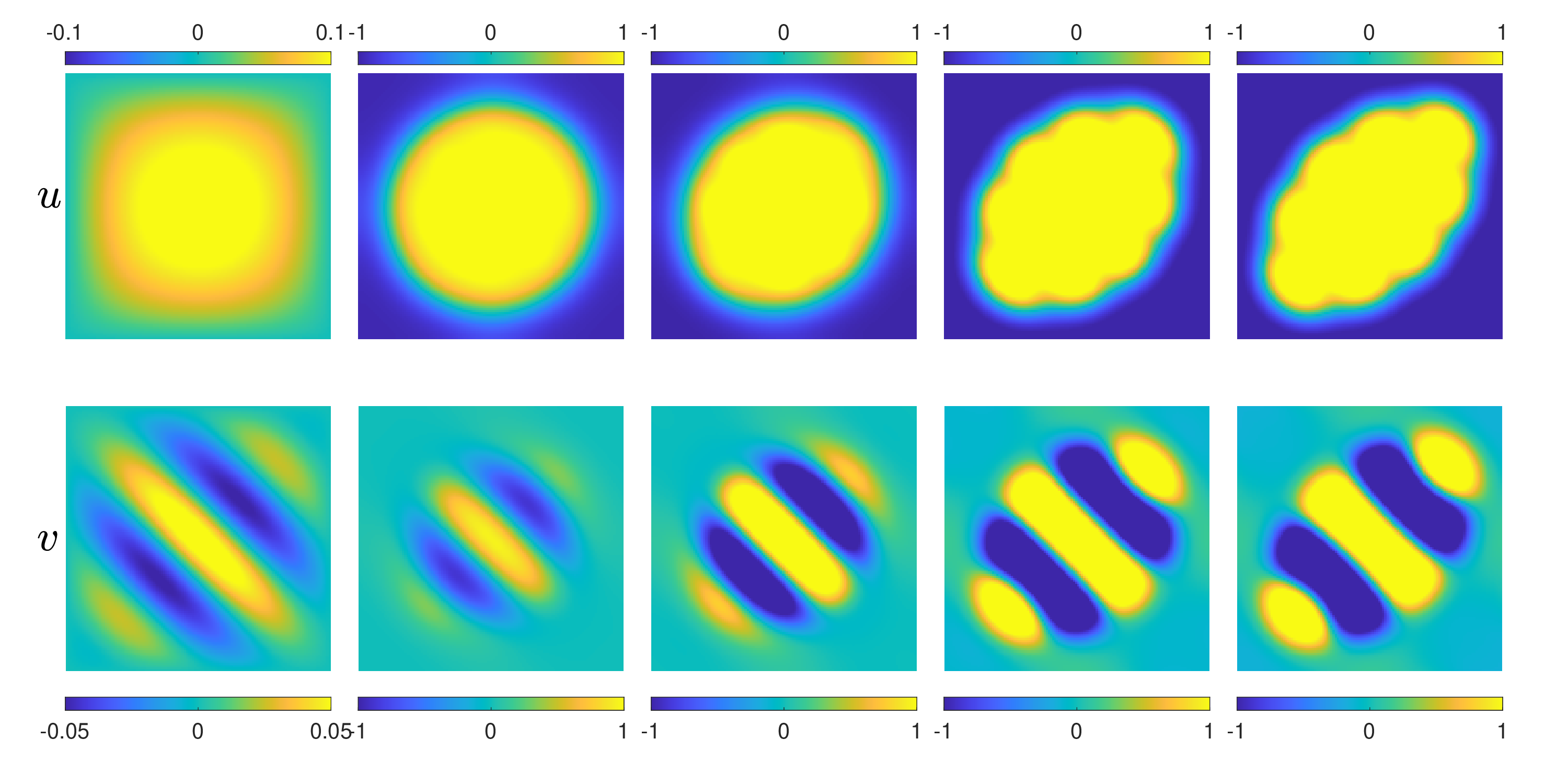}
	\caption{Evolution of $u_h$ (top row) and $v_h$ (bottom row) at $T=0,~0.3,~0.4,~0.8,~50$.}
	\label{fig:layer}
\end{figure}

Then, we study the phase transition behavior during the pattern formation process. With initial data (\ref{eq5.1}), we change the parameters to $\alpha=0.01$, $\beta=-0.9$, $\epsilon_u=0.05$, and $\epsilon_v=0.05$.
Fig. \ref{fig:layer} shows snapshots of the phase variables $u$ and $v$ at $T=0,~0.3,~0.4,~0.8,~50$, where a typical layered morphology emerges under the elliptical confinement and evolves into a steady state over time. 
It can be observed that $u$ describes the macroscopic phase separation between homopolymer and copolymer, whereas $v$ captures the microscopic phase separation occurring within the confined domain.
\subsection{Simulation of pattern formation}
\label{sec5.2}
In this subsection, we simulate some patterns that emerge under varying values of $\alpha$, $\sigma$, and $\tau_v$, using random initial data
\[
u_0 = -0.5 + \text{rand}(x,y), \quad v_0 = \text{rand}(x,y),
\]
where $\text{rand}(x,y)$ takes values in the range $[-1,1]$ at each grid point. Here, $\alpha$ varies in $[0,1]$,~ $\sigma$ in $[20,200]$ and $\tau_v$ in $[1,100]$, while the other parameters are fixed as $\tau_u=1$, $\beta=-1$, $\epsilon_u=0.04$, $\epsilon_v=0.02$, and $\Delta t=0.001$. We present the images of $v$ at $T=100$, by which time it has already reached a steady state.

\begin{figure}[!htb]
	\centering
	\includegraphics[width=0.85\textwidth]{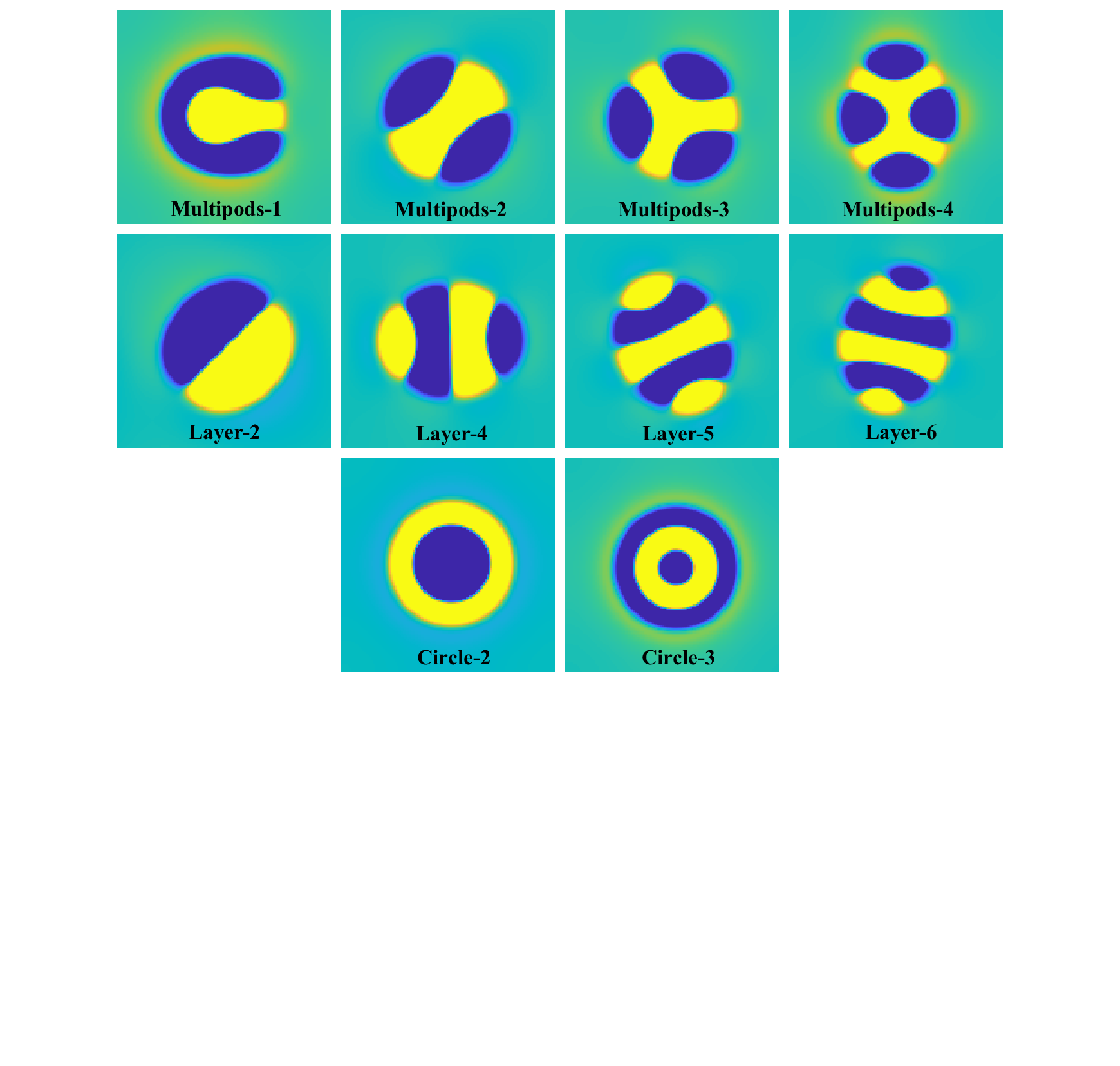}
	\caption{The pure type.}
	\label{4}
\end{figure}

\begin{figure}[!htb]
	\centering
	\includegraphics[width=0.85\textwidth]{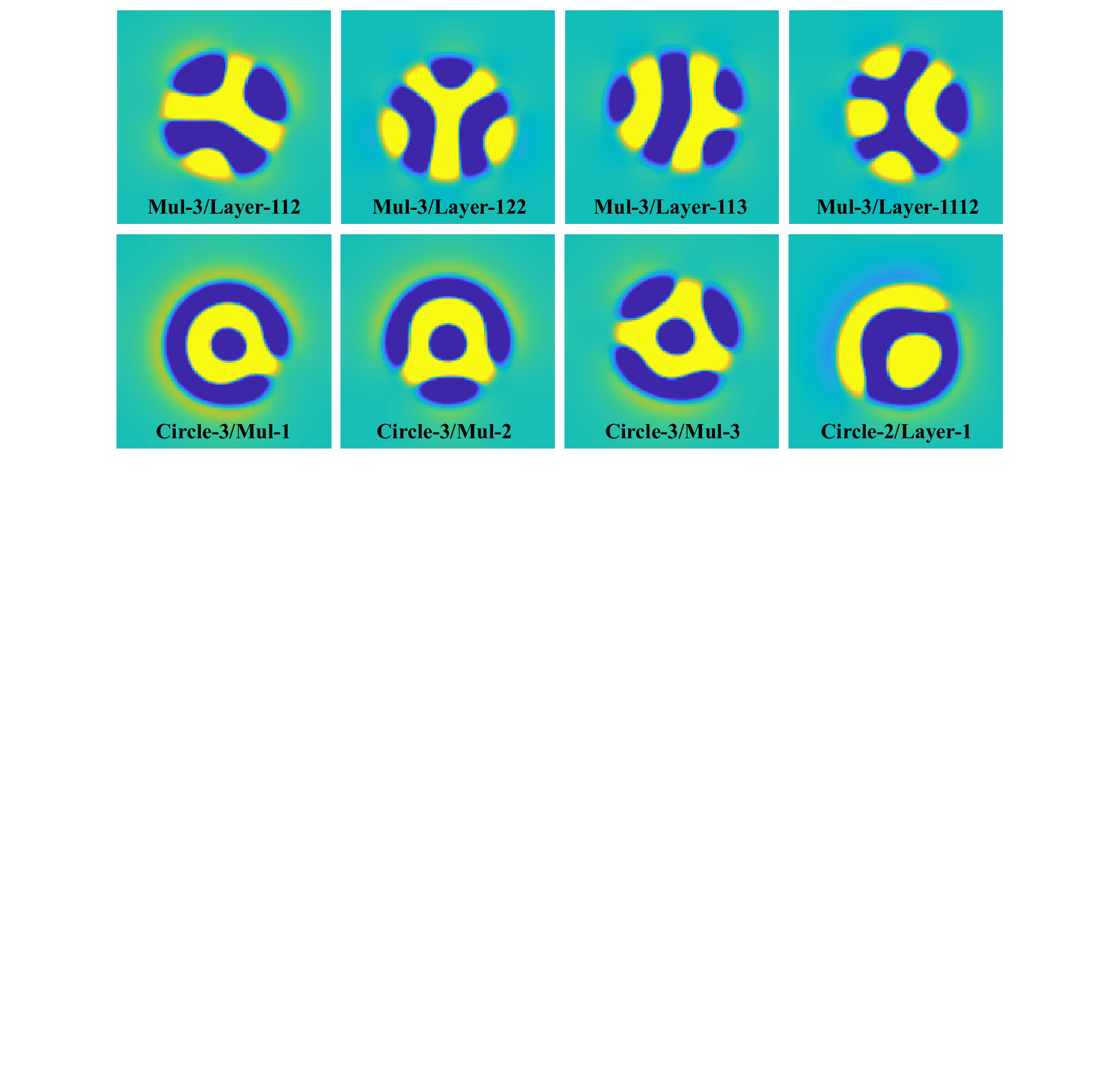}
	\caption{The mixed type.}
	\label{5}
\end{figure}

The results indicate that the pattern structures become more complex and that new morphologies emerge. We classify the patterns into two main categories, the pure and mixed types, which are shown in Figs. \ref{4} and \ref{5}, respectively.
Both figures use the same color scale as that for $v_h$ 
at $T=50$ in Fig.~\ref{fig:layer}.

For the pure type illustrated in Fig.~\ref{4}, three distinct morphological subcategories can be identified: multipods, layer, and circle structures. The multipods morphology (first row of Fig.~\ref{4}) features 1 to 4 footpoints, identified by counting the yellow regions on the surface. The layer morphology (second row of Fig.~\ref{4}) displays 2, 4, 5, and 6 layers at $\alpha=0$. Notably, Multipods-2 can also be interpreted as Layer-3; for clarity, this case is not shown again. The circle morphology (third row of Fig.~\ref{4}) is composed of alternating closed-ring blocks, giving an onion-like appearance. It can be concluded that $\sigma$ is proportional to both the number of footpoints and layers, that is, a larger value of $\sigma$ corresponds to a greater contact area between different blocks. The parameter $\alpha$ affects the affinity of the confining surface for different blocks, which explains why, in our simulations, the circle morphology appears when $\alpha > 0$, while the layer morphology is more commonly observed when $\alpha = 0$.

For the mixed type illustrated in Fig.~\ref{5}, three representative morphologies are observed. The first row corresponds to the Mul/Layer morphology, a hybrid structure combining multipods and layered features. For example, the label Mul-3/Layer-112 indicates that one of the three non-footpoint regions in Multipods-3 undergoes layering to form two layers, while the remaining regions maintain a single-layer structure. The second row corresponds to circle-dominant morphologies. The first three patterns are categorized as Circle/Mul type, where 1 to 3 footpoints protrude from the outer surface of Circle-3, respectively. The last pattern corresponds to the Circle/Layer morphology, characterized by an additional layer formed on the outer surface of Circle-2. These mixed morphologies generally occur at relatively large values of $\sigma$.

In summary, the simulation results collectively confirm a rich diversity of self-assembled patterns, providing insights into the physical
mechanisms governing their formation.

\section{Conclusion}
\label{sec6}
In this work, we propose first- and second-order exponential time differencing (ETD) schemes for the DCH model with multiple phases and numerous parameters, combined with the lumped mass finite element method in space. The theoretical analysis demonstrates that the proposed schemes satisfy the mass conservation property and the discrete energy dissipation law. We also establish the error estimates and the uniform $L^\infty$ boundedness of the numerical solutions, where the proof of the first-order scheme incorporates the higher-order consistency analysis. Numerical experiments demonstrate that the schemes are efficient, accurate, and suitable for long-time simulations. 
Furthermore, diverse pattern are observed under different parameter regimes, revealing the relationship between controlling parameters and the resulting morphologies. In addition, the proposed methods are readily applicable to other complex phase-field equations with strong stiffness, which will facilitate the development of higher-order and more efficient strategies in future studies.

\section*{Acknowledgments}
X. Li is partially supported by Beijing Normal University grant 312200502508. Z. Xu is partially supported by the National Natural Science Foundation of China (Grant No.12201021).

\begin{appendices}
	\section{Proof of Lemma \ref{le8}}
	\begin{proof}
		\quad We only need to estimate the difference of the energy.
		Let
		\begin{equation*}
			E_1=E_h(u_1,v_1),\quad {E}_2=E_h(u_2,v_2).
		\end{equation*} 
		Note that
		\begin{equation*}
			\|\nabla u_1\|^2=(\nabla u_1,\nabla u_1)=(\textbf{U}_1)^TA\textbf{U}_1=MM^{-1}A\textbf{U}_1\cdot \textbf{U}_1=-(\Delta _h\textbf{U}_1,\textbf{U}_1)_h,   
		\end{equation*}
		\begin{equation*}  \Big(W(u_1,v_1),1\Big)_h=\Big(W[\textbf{U}_1,\textbf{V}_1],\textbf{1}\Big)_h.
		\end{equation*}
		Thus,
		\begin{align*}
			E_2-E_1
			=&-\dfrac{\epsilon_u^2}{2}(\Delta _h\textbf{U}_2,\textbf{U}_2)_h+\dfrac{\epsilon_u^2}{2}(\Delta _h\textbf{U}_1,\textbf{U}_1)_h-\dfrac{\epsilon_v^2}{2}(\Delta _h\textbf{V}_2,\textbf{V}_2)_h+\dfrac{\epsilon_v^2}{2}(\Delta _h\textbf{V}_1,\textbf{V}_1)_h\\
			&+\Big(W[\textbf{U}_2,\textbf{V}_2],\textbf{1}\Big)_h-\Big(W[\textbf{U}_1,\textbf{V}_1],\textbf{1}\Big)_h+\dfrac{\sigma}{2}\|v_2-\bar{v}_2\|^2_{-1,\,h}-\dfrac{\sigma}{2}\|{v}_1-\bar{v}_1\|^2_{-1,\,h}\\
			=&:\,\epsilon_u^2I_1+\epsilon_v^2I_2+I_3+\sigma I_4,
		\end{align*}
		where
		\begin{align*}
			I_1:=&-\dfrac{1}{2}(\Delta _h\textbf{U}_2,\textbf{U}_2)_h+\dfrac{1}{2}(\Delta _h\textbf{U}_1,\textbf{U}_1)_h,\quad
			I_2:=-\dfrac{1}{2}(\Delta _h\mathbf{V}_2,\mathbf{V}_2)_h+\dfrac{1}{2}(\Delta _h\mathbf{V}_1,\mathbf{V}_1)_h,\\
			I_3:=&\Big(W[\mathbf{U}_2,\mathbf{V}_2],\textbf{1}\Big)_h-\Big(W[\mathbf{U}_1,\mathbf{V}_1],\textbf{1}\Big)_h,\quad
			I_4:=\dfrac{1}{2}\|v_2-\bar{v}_2\|^2_{-1,\,h}-\dfrac{1}{2}\|{v}_1-\bar{v}_1\|^2_{-1,\,h}.
		\end{align*}
		By using the Cauchy-Schwarz inequality and Taylor expansion, we obtain
		\begin{align*}
			I_1&=-(\Delta_h\textbf{U}_2,\textbf{U}_2-\textbf{U}_1)_h+\dfrac{1}{2}\Big(\textbf{U}_2-\textbf{U}_1,\Delta_h(\textbf{U}_2-\textbf{U}_1)\Big)_h\leq -(\Delta_h \textbf{U}_2,\textbf{U}_2-\textbf{U}_1)_h,\\
			I_2&\leq -(\Delta_h\mathbf{V}_2,\mathbf{V}_2-\mathbf{V}_1)_h,\\
			I_3&\leq\Big(\mathbf{U}_2-\mathbf{U}_1,f_1[\mathbf{U}_1,\mathbf{V}_1]\Big)_h+\Big(\mathbf{V}_2-\mathbf{V}_1,f_2[\mathbf{U}_1,\mathbf{V}_1]\Big)_h\\ &~+\dfrac{3B^2-1+|\alpha|+2|\beta| B}{2}\|\mathbf{U}_2-\mathbf{U}_1\|_h^2+\dfrac{3B^2-1+2|\beta| B+|\alpha|+2|\beta| B}{2}\|\mathbf{V}_2-\mathbf{V}_1\|_h^2,\\
			I_4&=\dfrac{1}{2}\Big((-\Delta_h)^{-1}(\mathbf{V}_2-\overline{\mathbf{V}}_2),(\mathbf{V}_2-\overline{\mathbf{V}}_2)\Big)_h-\dfrac{1}{2}\Big((-\Delta_h)^{-1}(\mathbf{V}_1-\overline{\mathbf{V}}_1),(\mathbf{V}_1-\overline{\mathbf{V}}_1)\Big)_h\\
			&=\Big((-\Delta_h)^{-1}(\mathbf{V}_1-\overline{\mathbf{V}}_1),\mathbf{V}_2-\mathbf{V}_1\Big)_h+\dfrac{1}{2}\Big((-\Delta_h)^{-1}(\mathbf{V}_2-\mathbf{V}_1),\mathbf{V}_2-\mathbf{V}_1\Big)_h\\
			&\leq\Big((-\Delta_h)^{-1}(\mathbf{V}_1-\overline{\mathbf{V}}_1),\mathbf{V}_2-\mathbf{V}_1\Big)_h+\dfrac{1}{2}\|(-\Delta_h)^{-1}\|_{\infty}\|\mathbf{V}_2-\mathbf{V}_1\|_h^2.
		\end{align*}
		Here, the last inequality follows from the Cauchy-Schwarz
		inequality and the relation
		\[
		\|(-\Delta_h)^{-1}\|_h
		= \rho\big((-\Delta_h)^{-1}\big)
		\leq \|(-\Delta_h)^{-1}\|_\infty,
		\]
		where $\|\cdot\|_h$ denotes the operator norm induced
		by the discrete norm $\|\cdot\|_h$, and $\rho(\cdot)$
		denotes the spectral radius.
		After rearrangement, we obtain
		\begin{equation*}
		\begin{aligned}
			E&_2-E_1\leq \,E_2-E_1+\kappa_1\tau_u\|
			\mathbf{U}_2-\mathbf{U}_1\|_h^2+\kappa_2\tau_v\|\mathbf{V}_2-\mathbf{V}_1\|_h^2\\
			&\leq \,\Big(-\epsilon_u^2\Delta_h\mathbf{U}_2+\kappa_1\tau_u\mathbf{U}_2+ f_1[\mathbf{U}_1,\mathbf{V}_1]-\kappa_1\tau_u\mathbf{U}_1,\mathbf{U}_2-\mathbf{U}_1\Big)_h\\
			&\quad+\Big(-\epsilon_v^2\Delta_h\mathbf{V}_2+\kappa_2\tau_v\mathbf{V}_2+ f_2[\mathbf{U}_1,\mathbf{V}_1]-\kappa_2\tau_v\mathbf{V}_1+\sigma(-\Delta_h)^{-1}(\mathbf{V}_1-\overline{\mathbf{V}}_1),\mathbf{V}_2-\mathbf{V}_1\Big)_h\\
			&\quad +\Big\{\dfrac{3B^2-1}{2}+\dfrac{|\alpha|+2|\beta| B}{2}\Big\}\|\mathbf{U}_2-\mathbf{U}_1\|_h^2\\
			&\quad +\Big\{\dfrac{3B^2-1+2|\beta| B}{2}+\dfrac{|\alpha|+2|\beta| B}{2}+\dfrac{\sigma}{2}\|(-\Delta_h)^{-1}\|_{\infty}\Big\}\|\mathbf{V}_2-\mathbf{V}_1\|_h^2,
		\end{aligned}
	\end{equation*}
		which yields the desired estimate provided that
		$\kappa_1 \geq C_{10}$ and $\kappa_2 \geq C_{11}$.
	\end{proof}
\end{appendices}

\bibliographystyle{cicp-num}
\bibliography{cicp-sample}

\end{document}